\documentclass[11pt]{amsart}
\usepackage[dvipsnames]{xcolor}
\usepackage{graphicx, amsmath, amssymb, amsthm, amsfonts, fullpage, latexsym, enumerate, tikz, tikz-cd, verbatim, mathtools, booktabs, float, xfrac}
\usepackage{lmodern}
\usepackage[backend=biber,style=alphabetic]{biblatex}
\usetikzlibrary{decorations.pathmorphing}
\tikzcdset{scale cd/.style={every label/.append style={scale=#1},
    cells={nodes={scale=#1}}}}
\usepackage{hyperref}
\hypersetup{colorlinks=true, linkcolor=blue, citecolor=magenta, urlcolor=blue}
\usetikzlibrary{decorations.pathmorphing}

\title{Multipermutohedral Chow Rings}

\author{Anastasia Nathanson}
\address{School of Mathematics, University of Minnesota, Minneapolis MN 55455}
\email{natha129@umn.edu}

\theoremstyle{definition}
\newtheorem{definition}{Definition}[section]
\newtheorem{remark}[definition]{Remark}
\newtheorem{example}[definition]{Example}
\theoremstyle{plain}
\newtheorem{lemma}[definition]{Lemma}
\newtheorem{proposition}[definition]{Proposition}
\newtheorem{corollary}[definition]{Corollary}
\newtheorem{theorem}[definition]{Theorem}

\newtheorem{question}[definition]{Question}

\newcommand{\C}{\mathbb{C}} 
\newcommand{\R}{\mathbb{R}} 
\newcommand{\Z}{\mathbb{Z}} 

\newcommand{\bG}{\mathbf{G}} 
\newcommand{\cS}{\mathcal{S}_\pi}
\newcommand{\cR}{\mathcal{R}}
\newcommand{\cF}{\mathcal{F}}
\newcommand{\bF}{\mathbf{F}}

\newcommand{\cV}{\mathcal{V}}
\newcommand{\symm}{\mathfrak{S}}
\newcommand{\xx}{\mathbf{x}}
\newcommand{\Gpn}{G_{n}^{(p)}}

\newcommand{\init}{{\operatorname{in}_\prec}}

\newcommand{\uS}{\underline{S}}
\newcommand{\uT}{\underline{T}}
\newcommand{\uV}{\underline{V}}

\DeclareMathOperator\hilb{\mathrm{Hilb}}
\newcommand{\supp}{\operatorname{supp}}
\newcommand{\spn}{\mathrm{span}}
\newcommand{\type}{\operatorname{type}}
\newcommand{\exc}{\operatorname{exc}}
\newcommand{\fy}{\mathrm{FY}_\pi}
\newcommand{\into}{\hookrightarrow}

\newcommand\<{\langle}
\renewcommand\>{\rangle}
\renewcommand{\phi}{\varphi}

\begin{document}

\begin{abstract}
    The multipermutohedral Chow ring was introduced in a series of papers by Clader, Damiolini, Eur, Huang, Li, and Ramadas to study moduli spaces with cyclic symmetry. 
    It is analogous to the Chow ring of a type $A$ permutohedral variety and generalizes those of type $B$. 
    In this work, we establish the combinatorial structure of the multipermutohedral Chow ring 
    through an explicit Gr\"obner basis, yielding a Feichtner-Yuzvinsky-type monomial basis. From this basis we
    derive a formula for the Hilbert series in terms of derangement polynomials and deduce $\gamma$-positivity.
    We compute equivariant Hilbert series under two natural group actions and construct combinatorial and equivariant maps 
    establishing  palindromicity and unimodality. 
\end{abstract}

\maketitle

\section{Introduction}

In this paper, we  study the combinatorics of the multipermutohedral Chow ring $A_\pi$ defined in a series of papers by Clader, Damiolini, Eur, Huang, Li, and Ramadas \cite{multi1, multi2, multi_main}.
Our starting point is the combinatorics of the Chow ring of the permutohedral variety. 
Feichtner and Yuzvinsky constructed a  Gr\"obner basis of this ring which gives a combinatorial monomial basis \cite{FY}; the Hilbert series is  the Eulerian polynomial; and the symmetric group acts by permuting the basis. 
We find analogues of all three for the multipermutohedral Chow ring.

Feichtner and Yuzvinsky \cite{FY} attached a graded ring $A(\mathcal{L}, \mathcal{G})$ to a finite atomic lattice together with a building set $\mathcal{G}\subseteq \mathcal{L}$, extending the Chow ring of De Concini and Procesi's wonderful compactification of a hyperplane arrangement complement \cite{deConcini-Procesi}. 
Their Gr\"obner basis theorem \cite[Theorem 2]{FY} shows this ring to be free over $\Z$, with a basis of standard monomials indexed by nested sets, now often called $\mathrm{FY}$-monomials. 
Taking $\mathcal{L}$ to be the Boolean lattice with its maximal building set produces the Chow ring of the permutohedral toric variety, whose Hilbert series is the Eulerian polynomial. 
Procesi \cite{procesi}, Dolgachev and Lunts \cite{DL}, and Stembridge \cite{stemb92, stemb94} studied the symmetric group action on this ring, and Lemma 3.1 in \cite{stemb92} gave a generating function exhibiting each graded piece as a permutation representation, with Young subgroups as orbit stabilizers.

Motivated by moduli spaces of rational curves with a cyclic symmetry,  Clader, Damiolini, Eur, Huang, Li and Ramadas \cite{multi1, multi2, multi_main}  
introduced multipermutohedral Chow rings.
Their construction generalizes the permutohedral Chow ring by allowing several copies of each element of $[n]:=\{1,\ldots, n\}$.
Fix a tuple $\pi = (\pi_1,\pi_2,\ldots,\pi_n)$ with each $\pi_i \geq 2$.
Assign each $i\in [n]$ a \emph{color class} $E_i$ of cardinality $ \pi_i$, whose elements can be visualized as $i$ decorated with $0,1,\ldots,\pi_i-1$ bars.
We will call $E := E_1 \sqcup \cdots \sqcup E_n$ the \emph{ground set}.
A subset $S \subseteq E$ is called \emph{$\pi$-colored} if $|S \cap E_i| \leq 1$ for every $i$, that is, $S$ uses each color at most once. 
Ordered by inclusion, the  $\pi$-colored sets $\cS$ form a meet-semilattice which plays the same role as the Boolean lattice does in the permutohedral case. 

The associated \emph{multipermutohedral Chow ring} is the quotient
$A_\pi := R/(I+J)$ where  $R$ is a polynomial algebra with two kinds of variables \[ R:=\Z\left[ \,\, \{x_S: S \in \cS\setminus \{\emptyset\}\} \,\,  \sqcup \,\, \{y_1,\ldots,y_n\} \,\, \right], \] 
the ideal $I$ is generated by $x_S x_T$ for incomparable pairs $S, T$, and the ideal $J$ by the linear forms $\vartheta_{i_a} = y_i + \sum_{S\ni i_a} x_S$ for every $i_a\in E_i$; see Section \ref{sec:ring}.
This
is the Chow ring of the multipermutohedral fan $\Sigma_\pi$ of \cite{multi_main}. 
At $\pi=(2,2,\ldots, 2)$, one recovers the cohomology of the toric variety for the type $B$ Coxeter fan; at $\pi=(p,p,\ldots, p)$, one recovers the ring studied in \cite{multi2}.

Our first main result 
establishes an analogue of Feichtner and Yuzvinsky's Gr\"obner basis in Theorem \ref{thm:grob_basis}. Consequently, the multipermutohedral Chow ring has the following monomial basis.

\medskip

\noindent
{\bf Corollary \ref{cor:monomial_basis}.}
 The multipermutohedral Chow ring $A_\pi$ is free over $\Z$  with a $\Z$-basis of monomials
    \[\fy := \left\{ \prod_{i=1}^\ell x_{S_i}^{f_i} \prod_{j\in Z} y_j\right\},\]
    whose indexing runs over all chains of $\pi$-colored sets $\emptyset=:S_0\subsetneq S_1 \subsetneq \cdots \subsetneq S_\ell$, along with all integer exponents $f_i$ with $0< f_i< |S_i\setminus S_{i-1}|$, and all subsets $Z\subseteq \{i: S_\ell\cap E_i = \emptyset\}$.

\medskip

\begin{example}\label{ex:intro-monomials}
    The tuple $\pi=(2, 2)$ defines the ground set $E=\{1, \bar{1}\}\sqcup \{2, \bar{2}\}$. The poset $\cS$ is given on the left. 
    The basis of the multipermutohedral Chow ring $A_{(2,2)}$ is on the right.

\noindent
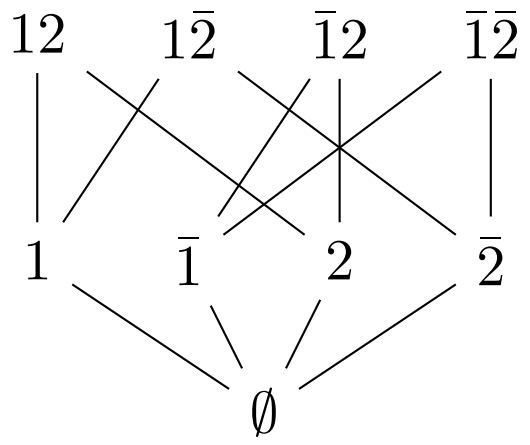
\begin{minipage}[c]{0.48\textwidth}
\centering
    \begin{tikzpicture}
      [scale=.5,auto=left]
       \node (emp) at (0, 0) {$\emptyset$};
      \node (10) at (-3,2) {$1$};
      \node (20) at (-1, 2) {$\bar{1}$};
      \node (01) at (1, 2) {$2$};
      \node (02) at (3, 2) {$\bar{2}$};
      
      \node (11) at (-3, 5) {$12$};
      \node (12) at (-1, 5) {$1\bar{2}$};
      \node (21) at (1, 5) {$\bar{1}2$};
      \node (22) at (3, 5) {$\bar{1}\bar{2}$};
      \foreach \from/\to in {emp/10, emp/20, emp/01, emp/02,  10/11, 10/12,  20/21, 20/22,  01/11, 01/21, 02/12, 02/22}
        \draw (\from) -- (\to);  
    \end{tikzpicture} 
    \end{minipage}
\hfill
\begin{minipage}[c]{0.48\textwidth}            
\begin{tabular}{c|c}\label{table:example_monomials}
            degree & $\fy$ basis \\
            \hline\hline
             $2$ & $y_1y_2$ \\
            $1$ & $x_{12}, x_{1\bar{2}}, x_{\bar{1}2}, x_{\bar{1}\bar{2}}, y_1, y_2$ \\
            $0$ & $1$
\end{tabular}
\end{minipage}
The dimensions of these graded pieces are the type $B$ Eulerian sequence $(1,6,1)$. This is consistent with the fact that $A_{(2,2,\ldots, 2)}$ is the cohomology ring of the toric variety for the type $B$ Coxeter fan.
\end{example}

Following an approach of Liao \cite{liao}, we group $\fy$ monomials according to the compositions determined by their supporting flags. This yields a closed formula for the Hilbert series.
To state it, we use $e_k(\pi_1,\ldots,\pi_n)$ to denote
the degree $k$ elementary symmetric polynomial in $\pi_1,\ldots,\pi_n$.
Additionally, we introduce Brenti's {\it excedance} $q$-analogue of the derangement numbers from \cite[Prop.~5]{brenti},
\[
d_k(q):=\sum_{\substack{\text{derangements }\\w\in\symm_k}} q^{\mathrm{exc}(w)},
\quad \text{ satisfying } \quad \sum_{k=0}^\infty d_k(q)\frac{z^k}{k!} =\frac{1-q}{e^{qz}-qe^z}.
\]

\medskip
\noindent {\bf Theorem \ref{thm:hilbert}.}
        The Hilbert series of the multipermutohedral Chow ring is  the following symmetric polynomial in  $\pi_1,  \ldots, \pi_n$ with coefficients in $\Z[q]$:
    \[\hilb(A_\pi, q) = \sum_{k=0}^n e_k(\pi_1, \ldots, \pi_n) \, (1+q)^{n-k} \, d_k(q) .\]

\medskip

As we explain in Section \ref{sec:hilbert}, the multipermutohedral Chow ring satisfies the K\"ahler package over $\R$. 
Consequently, Poincar\'e duality and the hard Lefschetz theorem imply that $\hilb(A_\pi, q)$ is palindromic and unimodal.
Theorem \ref{thm:hilbert} refines the palindromicity by showing that the coefficient polynomial of each $e_k(\pi_1, \ldots, \pi_n)$ is itself palindromic about $n/2$.
Since the derangement polynomials $d_k(q)$ are also unimodal \cite[Corollary 1]{brenti}, the formula provides a combinatorial proof of unimodality.

Theorem \ref{thm:hilbert} also yields $\gamma$-positivity of the Hilbert series, using the $\gamma$-positive expansion of the derangement polynomial
 $d_k(q)$ found in \cite[Theorem 1.4]{athan-sav} and \cite[Theorem 2.13]{athan}\footnote{Finding such a proof was inspired by the author's conversations with Lorenzo Vecchi during the BIRS-Oaxaca Workshop on
``Algebra and Geometry of Matroids” from September 27 to October 2, 2026.}; see Corollary \ref{cor:gamma}. 
Recall that a polynomial $h(q)$ of degree at most $n$ with $q^{n}h(1/q) = h(q)$ expands uniquely in the basis $\{q^{i}(1+q)^{n-2i}\}_{i=0}^{\lfloor n/2\rfloor}$ of the space of such palindromic polynomials, and it is called {\it $\gamma$-positive} when the resulting coefficients $\gamma_i$ are all nonnegative. Since each $q^i(1+q)^{n-2i}$ is palindromic and unimodal about the middle degree, $\gamma$-positivity implies both.

We next examine the equivariant structure of $A_\pi$ under two natural symmetry groups. 
The first group, $H_\pi = \symm_{\pi_1}\times\cdots \times \symm_{\pi_n}$, rearranges the elements inside each color class $E_i$. The second group $G_\pi$ does this and in addition interchanges color classes of equal size. Setting $m_p:=\#\{i:\pi_i=p\}$, this \emph{$\pi$-symmetry group} is $G_\pi := \symm_{m_2}[\symm_2]\times \symm_{m_3}[\symm_3]\times \cdots$, a product of wreath products containing $H_\pi$. The two groups coincide exactly when the elements of $\pi$ are all pairwise distinct. 

The action of $G_\pi$ permutes the variables of $R$ and preserves the ideal $I+J$, inducing a graded action on $A_\pi$. 
Moreover, $G_\pi$ preserves the standard monomial basis $\fy$ (Lemma \ref{lem:stable-under-action}). 
Consequently, each graded piece of $A_\pi$ is a permutation representation of $G_\pi$, and hence also of $H_\pi$.
In Section \ref{sec:equivariant-hilbert}, we compute the equivariant Hilbert series in this refined setting. 
Corollary \ref{cor:h_hilbert}  lifts the elementary symmetric polynomial $e_k(\pi_1, \ldots, \pi_n)$  to $H_\pi$-representations. 
For \emph{uniform} tuples $\pi=(p, \ldots, p)$, we give a closed form generating function for the $\symm_n[\symm_p]$-equivariant structure in Theorem \ref{thm:frob}. This specializes at $p=2$ to Stembridge's formula for the type $B$ Coxeter fan \cite[Theorem 7.6]{stemb94}.

\begin{example}\label{ex:group_orbits}
    For $\pi=(2,2)$, the group $G_{(2,2)}$ is the hyperoctahedral group of order $8$. The set $\fy^1$ splits into two orbits, the four $x_S$ variables and the pair $y_1, y_2$.
\end{example}

Having a permutation basis allows us to strengthen palindromicity and unimodality of the Hilbert series. 
The numerical statements about the dimensions of the graded pieces $\dim A^k = \dim A^{n-k}$ and $\dim A^k \leq \dim A^{k+1}$ for $k< \frac{n}{2}$ are implied by the existence of $G_\pi$-equivariant maps of representations 
\begin{equation}\label{eq:rep-maps}
    A^k \xrightarrow{\sim} A^{n-k} \qquad \text{and} \qquad A^k \hookrightarrow A^{k+1}
\qquad \text{for} \quad  k< \frac{n}{2},
\end{equation}
which in turn would be implied by $G_\pi$-equivariant maps of the $G_\pi$-sets of basis monomials 
\begin{equation}\label{eq:set-maps}
    \fy^k \xrightarrow{\sim} \fy^{n-k} \qquad \text{and} \qquad \fy^k \hookrightarrow \fy^{k+1}
\qquad \text{for} \quad  k< \frac{n}{2}.
\end{equation}
In \cite{ANR}, the author, with Angarone and Reiner, proved that both halves of \eqref{eq:set-maps} hold for
the Chow rings of all matroids. 
In the multipermutohedral setting, the palindromicity of the Hilbert series can be realized in the same way.

\medskip
\noindent {\bf Theorem \ref{thm:g_bijection}.}
    For every $\pi$, there are $G_\pi$-equivariant bijections $\fy^k \xrightarrow{\sim} \fy^{n-k}$ for $k< \frac{n}{2}$.
\medskip

The maps are explicit involutions, built by sending monomials to their complements that have the same $\pi$-colored sets in their support. 
For unimodality, we can also achieve \eqref{eq:set-maps} under the action of the smaller group $H_\pi$, by adapting set maps on monomials from \cite[Theorem 1.1]{ANR}.

\medskip
\noindent {\bf Theorem \ref{thm:h_equiv_maps}.}
For every $\pi$, there are $H_\pi$-equivariant injections $\fy^k \hookrightarrow \fy^{k+1}$ for $k< \frac{n}{2}$.
\medskip

\noindent For the larger group $G_\pi$, we establish unimodality at the level of representations, as shown in \eqref{eq:rep-maps}.

\medskip
\noindent{\bf Theorem \ref{thm:g_unimodal}.}
     For every $\pi$, there are $G_\pi$-equivariant injections $A^k \hookrightarrow A^{k+1}$ for $k< \frac{n}{2}$.
\medskip

These injections arise from a decomposition of $A_\pi$ into subspaces indexed by supporting flags. 
Each subspace is identified, up to a degree shift, with the underlying vector space of a monomial complete intersection. 
Multiplication by a Lefschetz element then gives the desired injections.

Proposition~\ref{prop:no-fixed} 
shows that when every value of $\pi$  occurs at least twice,  
no choice of $G_\pi$-stable bases admits a $G_\pi$-equivariant injection of sets from degree zero to degree one.
This obstruction is already visible in Example \ref{ex:intro-monomials}. As observed in Example \ref{ex:group_orbits}, neither of the two $G_\pi$-orbits in $\fy^1$ is a singleton. Since the unique element of $\fy^0$ is fixed by $G_\pi$, its image under any $G_\pi$-equivariant map must also be fixed. Thus, no such map exists.

\subsection*{Outline}
Section \ref{sec:background} introduces $\pi$-colored sets and defines the multipermutohedral Chow ring. 
Section \ref{sec:grob} constructs the Gr\"obner basis, derives the monomial basis, and computes the Hilbert series. 
The proof relies on a direct application of Buchberger's criterion; the complete syzygy analysis is deferred to Appendix \ref{appendix}.
Section \ref{sec:equivariant-hilbert} introduces the two group actions and lifts the Hilbert series into the representation setting. Section \ref{sec:equivariant-maps} constructs the equivariant bijections and injections. Finally, Section \ref{sec:future} presents some future directions.

\subsection*{Tools and AI Disclosure}
Gemini 3.6 was used only to check for spelling and grammatical mistakes in the final stages of editing this manuscript.
The author is responsible for all of the mathematical
arguments and the content of the article.

\subsection*{Acknowledgments} 
The author learned about multipermutohedral Chow rings in a minicourse taught by Chris Eur at the Summer School in Algebraic Combinatorics held by MPI Leipzig. The author would like to thank Vic Reiner for suggesting this project and for his continued guidance. The author is grateful for helpful conversations with Robbie Angarone, Andy Berget, Petter Br\"nd\'en, Elise Catania, Melody Chan, Yairon Cid Ruiz, Emily Clader, Nursel Erey, Chris Eur, Yifan Guo, Daoji Huang, Carly Klivans, Shiyue Li, Hsin-Chieh Liao, Marcell Manivel, Jacob Matherne, Joe McDonough, Ethan Partida, Sasha Pevzner, Dusty Ross, and Lorenzo Vecchi. 
She extends special thanks to Robbie Angarone and Ethan Partida for their help with computing. The author received partial support from NSF grants DMS-2053288 and DMS-2054436.

\section{Background}\label{sec:background}

Throughout, let $\pi = (\pi_1, \ldots, \pi_n)$ be a tuple with integer entries $\pi_i\geq 2$. This tuple determines all constructions in this paper.
For each $i\in [n]$, define a \emph{color class} 
$E_{i} := \{i_1, i_2, \ldots, i_{\pi_i}\} \cong [\pi_i]$.
Together, their union $E:=E_1 \sqcup E_2 \sqcup \dots \sqcup E_n$ is the \emph{ground set}.  

A subset $S\subseteq E$ is \emph{$\pi$-colored} if $|S\cap E_i|\leq 1$ for each $i\in [n]$. 
We will follow a standard 
notational convention from type $B$ Weyl groups and wreath product groups $\symm_n[\Z/m\Z]$, identifying $E_{i} := \{i_1, i_2, \ldots, i_{\pi_i}\}
=\{ i,\bar{i},\bar{\bar{i}},
\bar{\bar{\bar{i}}},\ldots\}$,
allowing up to $\pi_i-1$ bars
to appear on the number $i$.

\begin{example} When $\pi=(3,2,4)$, the ground set is
$E=\{1,\bar{1},\bar{\bar{1}},
2,\bar{2},
3,\bar{3},\bar{\bar{3}},
\bar{\bar{\bar{3}}}\}$,
and $\{2,\bar{\bar{3}}\}$ is a $\pi$-colored set, while $\{2, 3, \bar{\bar{3}}\}$ is not. 
\end{example}

Denote the collection of  $\pi$-colored sets by $\cS$. Ordered by inclusion, this forms a meet-semilattice.
\begin{example}
Consider the tuple $\pi = (2,3)$. 
The Hasse diagram of $\mathcal{S}_{(2,3)}$ is below.

    
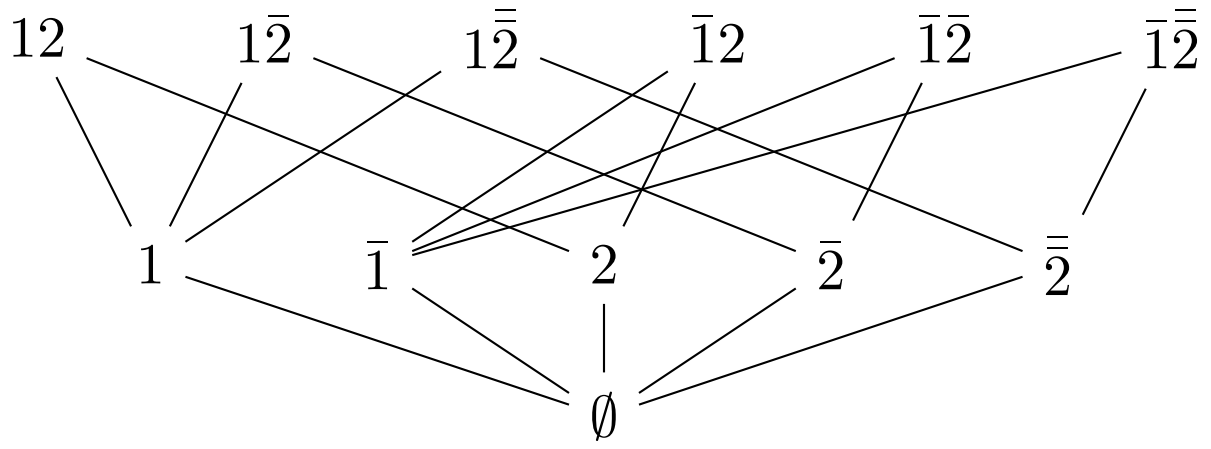
\begin{center}
    \begin{tikzpicture}
      [scale=.5,auto=left]
       \node (emp) at (0, 0) {$\emptyset$};
      \node (10) at (-6,2) {$1$};
      \node (20) at (-3, 2) {$\bar{1}$};
      \node (01) at (0, 2) {$2$};
      \node (02) at (3, 2) {$\bar{2}$};
      \node (03) at (6, 2) {$\bar{\bar{2}}$};
      
      \node (11) at (-7.5, 5) {$12$};
      \node (12) at (-4.5, 5) {$1\bar{2}$};
      \node (13) at (-1.5, 5) {$1\bar{\bar{2}}$};
      \node (21) at (1.5, 5) {$\bar{1}2$};
      \node (22) at (4.5, 5) {$\bar{1}\bar{2}$};
      \node (23) at (7.5, 5) {$\bar{1}\bar{\bar{2}}$};
      \foreach \from/\to in {emp/10, emp/20, emp/01, emp/02, emp/03, 10/11, 10/12, 10/13, 20/21, 20/22, 20/23, 01/11, 01/21, 02/12, 02/22, 03/13, 03/23}
        \draw (\from) -- (\to);  
    \end{tikzpicture} 
    \end{center}
\end{example}

For each $\pi$-colored set $S$, we define the following sets:
\begin{itemize}
    \item The \emph{underlying} set of $S$ is $\underline{S}\coloneq \{i\colon E_i\cap S \neq \emptyset\}\subseteq[n]$.
    \item  The \emph{zero} set of $S$ is $\mathring{S} \coloneq \{i\colon E_i\cap S = \emptyset\} = [n]\setminus \underline{S}$.
\end{itemize}

\begin{lemma}\label{lemma:join_existence}
    The join $S \cup T$ of $S, T\in \cS$ exists if and only if
    for every $i$ in both of their underlying sets, $i\in \underline{S}\cap\underline{T}$, we have that
    $S\cap E_i = T\cap E_i$.
\end{lemma}

\begin{proof}
If $S$ and $T$ contain distinct elements of some common color class, then no $\pi$-colored set can contain both $S$ and $T$.
Conversely, if $S\cap E_i=T\cap E_i$ for every $i\in\uS\cap\uT$, then their union $S\cup T$ is $\pi$-colored and is the least upper bound of $S$ and $T$. \qedhere

\end{proof}

\begin{remark}\label{remark:boolean}
    Whenever the join of two $\pi$-colored sets  $S, T$ exists, the interval $[S\cap T, S\cup T]\subseteq \cS$ is Boolean, so joins and meets may be computed as  unions and intersections, respectively.
\end{remark}

\subsection{Multipermutohedral Chow ring}\label{sec:ring}
%

Given a tuple $\pi=(\pi_1, \pi_2, \dots, \pi_n)$, the associated \emph{multipermutohedral Chow ring} is the ring $A_\pi := R/(I+J)$ where  
$R$ is a polynomial algebra with two kinds of variables \[ R:=\Z\left[ \,\, \{x_S: S \in \cS\setminus \{\emptyset\}\} \,\,  \sqcup \,\, \{y_1,\ldots,y_n\} \,\, \right], \]
with ideals
 $I = \<x_S x_T \colon S \text{ and } T \text{ are incomparable} \>$  and 
\[J = \left \< \vartheta_{i_a} \colon i_a\in E_i \subseteq E\right\> \qquad \text{where}\qquad \displaystyle \vartheta_{i_a} \coloneq y_i + \sum_{\substack{S \in \cS: \\ S \ni i_a}} x_S.\]

 \noindent 

 This is the Chow ring of the multipermutohedral fan $\Sigma_\pi$, which is studied in \cite{multi_main} and, in more special cases, in \cite{multi1} and \cite{multi2}. 
 Our arguments depend only on the combinatorics of $\pi$-colored sets; thus,  we will not use the fan structure. For the geometry of this fan, refer to \cite{multi_main}.

\begin{remark}\label{remark:ring-presentation}
   The presentation in \cite{multi_main} is slightly different.  There the Chow ring of the multipermutohedral fan is $A_\pi= \hat{R}/(I+\hat{J})$ for $\hat{R} = \Z[x_S\colon S\in \cS\setminus \{\emptyset\}]$, and the ideal $I$ is unchanged, but 
    \[\hat{J} = \left\langle \sum_{\substack{S \in \cS: \\ S \ni i_a}} x_S - \sum_{\substack{S \in \cS: \\ S \ni i_b}} x_S \colon i_a, i_b\in E_i\subseteq E\right\rangle.\] 
This presentation is equivalent to the one in the definition above by mapping the ring  $R \to \hat{R}$ via 
     \[x_S \mapsto x_S \quad \text{for } S\in \cS\setminus \{\emptyset\} \qquad \text{and} \qquad y_i \mapsto  -\sum_{\substack{S \in \cS: \\ S \ni i_a}} x_S  \quad \text{for some } i_a\in E_i\subseteq E.\]
\end{remark}

\section{Gr\"obner basis and its consequences}\label{sec:grob}

To analyze $A_\pi$, we construct an explicit Gr\"obner basis for its defining ideal $I+J$ in close analogy to the one Feichtner and Yuzvinsky \cite{FY} gave for Chow rings of atomic lattices. The resulting standard monomials form a basis indexed by flags of $\pi$-colored sets, together with some additional data. 
We recall some Gr\"obner basis theory for polynomial rings over $\Z$, as it is used in \cite{FY, ANR}, with particular attention to \emph{monic Gr\"obner bases}.

\begin{definition}
Given a polynomial ring $\Z[\xx]=\Z[x_1,\ldots,x_n]$ with integer coefficients, a linear order $\prec$ on the set of all monomials 
is called a \emph{monomial ordering} if it is a \emph{well-ordering} 
with this property: $\xx^\alpha \prec \xx^\beta$ implies
$\xx^\alpha \xx^\gamma \prec \xx^\beta \xx^\gamma$
for all $\alpha,\beta,\gamma$ in $\{0,1,2,\ldots\}^n$.
For nonzero $f=\sum_\alpha c_\alpha \xx^\alpha$ in $\Z[\xx]$,
let $\init(f)=\xx^\beta$ be the $\prec$-largest monomial 
in $f$ with $c_\beta \neq 0$, and say $f$ is {\it $\prec$-monic} if $c_\beta=\pm 1$.

Having fixed a monomial order $\prec$, for any ideal $I \subseteq \Z[\xx]$, one calls a subset $\bG=\{g_1,\cdots,g_t\} \subseteq I$
a {\it monic Gr\"obner basis for $I$} 
(with respect to $\prec$) if 
\begin{itemize} 
\item each $g_i$ in $\bG$ is $\prec$-monic, and 
\item every nonzero $f$ in $I$ has $\init f$
divisible by at least one of 
$\{\init g_1, \ldots, \init g_t\}$. 
\end{itemize}
Call $\xx^\alpha$ a \emph{$\bG$-standard monomial}
with respect to $\prec$ 
if $\xx^\alpha$ is divisible by none of 
$\{\init g_i\}_{i=1,2,\ldots,t}$.
\end{definition}

Not every ideal in  $\Z[\xx]$ has a monic Gr\"obner basis; for example 
$I = (2)$ does not. However,
when $I$ {\it has} a monic Gr\"obner basis $\bG$, it follows that  
\begin{itemize}
    \item $\bG$ generates $I$ as an ideal,
and 
\item the quotient ring $\Z[\xx]/I$ is a free $\Z$-module, 
having a $\Z$-basis given by the $\bG$-standard monomials $\{\xx^\alpha\}$ with respect to $\prec$.
\end{itemize}

\subsection{A Gr\"obner basis and the resulting standard monomials}

Define a partial order 
on the variables of the polynomial ring 
\[R=\Z[\,\{x_S: S\in \cS\setminus \{\emptyset\}\}\sqcup\{y_i:i\in [n]\}\,]\]
by declaring  $y_i< x_S$ for all $i\in [n]$  and nonempty $S\in \cS$, and $x_T< x_S$ for nonempty $S,T$ with $|T| > |S|$. 
Let $\prec$ be any monomial ordering on $R$ whose restriction to variables extends this partial order.

\begin{theorem}\label{thm:grob_basis}
Let $\bG := \{g_{S,T}, g_{i, S}\}$ be the family of polynomials shown in Table \ref{table:grob_basis} indexed by pairs of distinct sets  $S,T\in\cS$ and $i\in [n]$.  
Then with respect to 
any monomial ordering $\prec$, as defined above, the set $\bG$ forms a $\prec$-monic Gr\"obner basis for
the ideal $I+J$ that defines $A_\pi=R/(I+J)$.

\end{theorem}

\begin{table}[ht] 
\centering
\begin{tabular}{|c|c|c|}\hline
condition& $g_{i, S}$& $\init(g_{i,S})$
\\
on $(i, S)$ & & 
\\ \hline \hline && \\
$S=\emptyset$ & $y_i^2$ & $y_i^2$ 
\\ && \\ \hline && \\
$S\neq \emptyset$ and & $x_S y_i$ & $x_S y_i$\\
$i\in \underline{S} $ &  & \\
&& \\
\hline
\end{tabular}
\quad 
\begin{tabular}{|c|c|c|}\hline
condition & $g_{S, T}$& $\init(g_{S,T})$
\\ 
on $(S, T)$ &  &  \\ 
\hline \hline &&  \\
$S \not\subseteq T$ and & $x_S x_T$ & $x_S x_T$
\\
$T \not\subseteq S$ &  & \\
&& \\ \hline && \\
$S =\emptyset, T \neq \emptyset$  & $\displaystyle  \bigg( \sum_{\substack{U \in \cS: \\ U \supseteq T}} x_{U} \bigg)^{|T|}+\prod_{i\in \underline{T}} y_i$  
& $x_T^{|T|}$ \\
&& \\ \hline && \\
$\emptyset \neq S \subsetneq T$ & $\displaystyle x_{S} \bigg(\sum_{\substack{U \in \cS: \\ U \supseteq T}} x_{U} \bigg)^{|T| - |S|}+x_{S}\prod_{i\in (\underline{T}\setminus \underline{S})} y_i$
& $\displaystyle x_{S} x_{T}^{|T|-|S|}$ 
\\
&& \\ \hline
\end{tabular}
\caption{Gr\"obner basis $\bG$ of the ideal defining the ring $A_\pi$.}
\label{table:grob_basis}
\end{table}

The proof proceeds in two steps: Proposition \ref{prop:containment} establishes that $\bG$ generates the ideal $I+J$, and Proposition \ref{prop:buch} proves it forms a Gr\"obner basis for $I+J$. 
Both proofs proceed by case analysis and are given in Appendix \ref{appendix}.

\begin{proposition}\label{prop:containment}
 Inside $R$, the ideal generated by the set $\bG$ defined in Theorem \ref{thm:grob_basis} is $I+J$. 
\end{proposition}

\begin{proposition} \label{prop:buch}
For monomial orders $\prec$ on $R$ defined as above, the set $\bG$ defined in Theorem \ref{thm:grob_basis} is a monic Gr\"obner basis for $I+J$.
\end{proposition}


The Gr\"obner basis characterization immediately yields a combinatorial description of a monomial basis for $A_\pi$  that will be crucial for the remainder of this work.

\begin{corollary}\label{cor:monomial_basis}
The multipermutohedral Chow ring $A_\pi$ is a free $\Z$-module with $\Z$-basis given by 
\[
   \fy \coloneq \left\{ \prod_{i=1}^\ell x_{S_i}^{f_i}  \prod_{j\in Z} y_j \right\},
\]
where the indexing set for the monomials runs through all flags
$\emptyset := S_0 \subsetneq S_1 \subsetneq \cdots \subsetneq S_\ell$
of $\pi$-colored sets, exponents
$0<f_i < |S_i\setminus S_{i-1}|$,
and subsets $Z\subseteq \mathring{S_\ell}$.
\end{corollary}

Since $A_\pi$ is graded, we write $A_\pi = \bigoplus_{k\geq 0} A^k$ and 
denote the set of degree-$k$ basis monomials by $\fy^k$.
We name the collection of flags of $\pi$-colored sets that can be the support of an $\fy$ monomial 
\[\bF := \{\emptyset = S_0 \subsetneq S_1 \subsetneq \cdots \subsetneq S_\ell : S_i\in \cS,\, |S_i\setminus S_{i-1}|> 1, \, i \in [\ell]\}.\]

For a monomial $a = \prod_{i=1}^{\ell} x_{S_i}^{f_i}\prod_{j \in Z} y_j \in \fy$, we define its \emph{support} as the image under the map 
\[\supp:\fy\to \bF \qquad \text{where} \qquad  \prod_{i=1}^{\ell} x_{S_i}^{f_i}\prod_{j \in Z} y_j  \mapsto (S_1, \ldots, S_\ell) =: \cF.\]

Let $\alpha_i := |S_i \setminus S_{i-1}|$ for $i = 1,\dots,\ell$. The composition $\alpha = (\alpha_1,\dots,\alpha_\ell) \models |S_\ell|$ is the \emph{jump type} of the monomial $a$, as defined in \cite[\S 4.4]{multi2}.  
We define the \emph{type} of an $\fy$ monomial to be $\type(a)= \big(\underline{\cF}, f_\ast , Z\big)$,
the tuple consisting of $\underline{\cF} := (\underline{S_1}, \ldots, \underline{S_\ell})$, the flag of underlying sets of $\cF$; the sequence of exponents  $(f_1, \ldots, f_\ell) =: f_\ast$; and the set $Z\subseteq \mathring{S_\ell}$.
Observe that an $\fy$ monomial is entirely determined by its type together with its top set $S_\ell$, which may be any $\pi$-colored set
whose underlying set is precisely $\underline{S_\ell}$. 
The rest of the flag is then recovered as $S_i = S_\ell \cap \bigsqcup_{j \in \underline{S_i}} E_j$.

\begin{lemma}\label{lem:top-degree}
   For any $\pi=(\pi_1, \pi_2, \dots, \pi_n)$, the multipermutohedral Chow ring vanishes in degrees strictly above $n$; that is, $\displaystyle A_\pi = \bigoplus_{k=0}^n A^k$.
   Additionally, $A^n$ is $\Z$-spanned by $y_1y_2\cdots y_n$.
\end{lemma}

\begin{proof}
Let $a\in \fy$ be a monomial of type $(\underline{\cF},  f_\ast, Z)$, so that $\deg(a) = |Z|+f_1+\cdots+f_\ell$.  
The total degree of this monomial is bounded by 
 \[|Z| + \sum_{i=1}^\ell f_i \leq 
 n-|S_\ell| + \sum_{i=1}^{\ell} (|S_i| - |S_{i-1}| -1) =  n- |S_\ell| + |S_\ell| - \ell = n-\ell.\] 

\noindent   
 The maximal degree is  achieved when $\ell = 0$ and  $|Z| = n$, which means that the top degree piece $A^n$ is spanned by $y_1y_2\dots y_n$. 
\end{proof}

\subsection{Hilbert series}\label{sec:hilbert}
The multipermutohedral Chow ring $A_\pi$ satisfies the K\"ahler package over $\R$. 
To see this, for each $i\in[n]$, 
let $\Sigma_i$ denote the one-dimensional fan consisting of the rays generated by the images of the standard basis vectors in $\R^{E_i}/\R\mathbf 1$, together with the origin. 
Each $\Sigma_i$ is the Bergman fan of the uniform matroid $U_{2,\pi_i}$ and hence is Lefschetz. 
By \cite[\S 5]{ADH}, their product is also Lefschetz.
The multipermutohedral fan $\Sigma_\pi$ is the barycentric subdivision of $\prod_{i=1}^n\Sigma_i$ \cite{multi_main}. 
In particular, these two simplicial fans have the same support. It follows from  \cite[\S 5]{ADH} that the multipermutohedral fan has the K\"ahler package.
It follows from Poincar\'e duality and the hard Lefschetz theorem that $\hilb(A_\pi,q)$ is palindromic and unimodal.

For uniform $\pi=(p,\ldots,p)=(p)^n$, the additive decomposition of Clader, Damiolini, Li, and Ramadas \cite[Theorem 4.13]{multi2} also provides a combinatorial explanation for palindromicity. 
We give an alternative computation of the Hilbert series for arbitrary $\pi$ in terms of classical combinatorial objects.

\begin{definition}
A permutation $w \in \symm_k$ is a \emph{derangement} if $w(i) \ne i$ for every $i \in [k]$, and its excedance number is $\exc(w) = \#\{i \in [k] : w(i) > i\}$. 
The \emph{excedance $q$-analogue of the derangement numbers} is
\[d_k(q):=\sum_{\substack{\text{derangements }\\w\in\symm_k}} q^{\exc(w)}. \]
\end{definition}

The first few are
\[d_0(q) = 1, \quad d_1(q) = 0, \quad d_2(q) = q, \quad d_3(q) = q + q^2, \quad d_4(q) = q + 7q^2 + q^3.\]

\begin{proposition}\cite[Prop.~5]{brenti}
The polynomials $d_k(q)$ have exponential generating function
    $$\sum_{k=0}^\infty d_k(q)\frac{z^k}{k!} =\frac{1-q}{e^{qz}-qe^z}.$$
    Each $d_k(q)$ is palindromic and unimodal.
\end{proposition}

\begin{theorem} \label{thm:hilbert}  
    The Hilbert series of the multipermutohedral Chow ring is  the following symmetric polynomial in the variables $\pi_1,  \ldots, \pi_n$ with coefficients in $\Z[q]$:
    \[\hilb(A_\pi, q) = \sum_{k=0}^n e_k(\pi) \,\, d_k(q) \,\, (1+q)^{n-k} .\]
Here $e_k (\pi):=\sum_{1 \leq i_1 <\cdots <i_k \leq n} \pi_{i_1} \cdots \pi_{i_k}$ is the $k$-th elementary symmetric polynomial in $\pi_1, \ldots, \pi_n$.
\end{theorem}

 This theorem provides a combinatorial proof of palindromicity and unimodality of $\hilb(A_\pi, q)$ independent of the K\"ahler package. We use an argument similar to one found in \cite[Lemma 3.1]{stemb92}, recently used by  Liao \cite{liao}. 

\begin{proof}
    Fix $\pi$ of length $n$. We compute  $\hilb(A_\pi,q) = \sum_{a \in \fy}q^{\deg a}$ by grouping $\fy$ monomials  
    $a=\prod_{i=1}^\ell x_{S_i}^{f_i}  \prod_{j\in Z} y_j$ by their type.
    For a fixed type with underlying flag $\underline{\cF}$, name the largest underlying set $F := \underline{S_\ell}$ and let $k:= |F|$.
    The monomials of this type correspond to a choice of a $\pi$-colored set with underlying set $F$, and there are $\prod_{j \in F} \pi_j$ of them, one for each choice of an element of $E_j$ for every $j \in F$.
    
 Now, we sum over all types where $|F| = k$. 
 Given an underlying set $F$ and a composition $\alpha \models k$, a chain of jump type $\alpha$ is built by choosing which $\alpha_1$ elements of $F$ lie in $\underline{S_1}$, then which $\alpha_2$ of the remaining ones lie in $\underline{S_2}$, and so on, so there are $\binom{k}{\alpha_1\,\cdots\,\alpha_\ell}$ of them. 
 
 For each such chain, the exponents satisfy $0 < f_i < \alpha_i$. Note that if $\alpha_i<2$, there is no possible $f_i$. Thus, we only sum over jump types where each $\alpha_i\geq 2$, and for each such tuple, the choices of $f_1,\dots,f_\ell$ contribute the following to $q^{\deg(a)}$:
\[\prod_{i=1}^{\ell}(q + q^2 + \cdots + q^{\alpha_i-1}) = \prod_{i=1}^{\ell}\frac{q - q^{\alpha_i}}{1-q}.\]
Lastly, the choice of subset $Z \subseteq [n]\setminus F$ contributes $\sum_{Z \subseteq [n]\setminus F} q^{|Z|}=(1+q)^{n-k}$.
    Hence, the Hilbert series of the multipermutohedral Chow ring is computed by
    \begin{equation}\label{eq:hilbert-long}
        \hilb(A_\pi, q) = \sum_{k=0}^n (1+q)^{n-k} 
        \left(\sum_{\ell\geq 0} \sum_{\substack{\alpha\models k \\ \alpha_i\geq 2}} \binom{k}{\alpha_1 \: \dots \: \alpha_\ell} \prod^\ell_{i=1} \frac{q-q^{\alpha_i}}{1-q}\right)\left( \sum_{F\in \binom{[n]}{k}} \prod_{j\in F} \pi_j \right).
    \end{equation}
     The last factor is the expansion of the elementary symmetric function $e_k(\pi)$.
     To see the derangement polynomial, set $C(z) := \sum_{m\ge2}\frac{q-q^m}{1-q}\frac{z^m}{m!}$.  Writing each exponential as its Taylor series and subtracting coefficient-wise, we get $e^{qz}-qe^z = \sum_{m\ge0}(q^m-q)\frac{z^m}{m!} = (1-q)(1-C(z)),$ where the $m=0,1$ terms contribute $1-q$ and $0$ respectively. Thus, the middle factor in \eqref{eq:hilbert-long} is 
     \[\left[\frac{z^k}{k!}\right]\sum_{\ell\ge0}C(z)^\ell = \left[\frac{z^k}{k!}\right]\frac{1-q}{e^{qz}-qe^z} = d_k(q). \qedhere\]
\end{proof}

\begin{remark}\label{remark:jump-sequence}
For $\pi=(p)^n$, 
the intermediate identity in Equation \eqref{eq:hilbert-long} recovers the Hilbert series of the additive decomposition of $A^\bullet(\overline{\mathcal L}^{p}_n)$ from \cite[Theorem 4.13]{multi2}.
This is the Chow ring of the moduli space $\overline{\mathcal{L}}_n^p$ of rational curves with a cyclic automorphism of order $p$ and $n$ weighted orbits.
Our Hilbert series identity evaluates the sum over jump types as the derangement polynomial $d_k(q)$.
\end{remark}

\begin{remark}\label{remark:non-equivariant-uniform}
When $\pi = (p)^n$,  our theorem gives the exponential generating function
\begin{equation}
    \sum_{n=0}^\infty \frac{z^n}{n!} \hilb(A_{(p)^n}, q) = \frac{(1-q)e^{z(1+q)}}{e^{pqz}- qe^{pz}}.
\end{equation}
When $\pi = (2,2, \ldots, 2)=(2)^n$, this function recovers the generating function for type $B$ Eulerian polynomials, found in \cite[Theorem 7.6]{stemb94}. Our formula generalizes this to  $\pi=(p)^n$.
\end{remark}

The Hilbert-series formula also makes $\gamma$-positivity transparent, using the following result for derangement polynomials.

\begin{theorem}[\cite{athan}]\label{thm:derangement-gamma}
The derangement polynomial has the expansion
\[\displaystyle d_k(q)
= \sum_{i=0}^{\lfloor k/2\rfloor} \xi_{k, i} q^i (1+q)^{k-2i}, \qquad 
\text{where} \qquad \xi_{k,i}\in\Z_{\ge0}.\] In particular, $d_k(q)$ is $\gamma$-positive.
\end{theorem}

\begin{corollary}\label{cor:gamma}
For every tuple $\pi$, the Hilbert series of the multipermutohedral Chow ring is $\gamma$-positive. More precisely,
\[
\hilb(A_\pi,q)
=\sum_{i=0}^{\lfloor n/2\rfloor}
\gamma_i(\pi)q^i(1+q)^{n-2i}
\qquad \text{where} \qquad
\gamma_i(\pi)
=\sum_{k=2i}^{n}e_k(\pi) \xi_{k,i}\,\ge 0,
\]
with $e_k(\pi)$ denoting the $k$-th elementary symmetric polynomial in $\pi_1,\ldots,\pi_n$,  
and $\xi_{k,i}$ denoting the coefficients in Theorem  \ref{thm:derangement-gamma}.
\end{corollary}

\begin{proof}
 First, we substitute the expansion of $d_k(q)$ from Theorem \ref{thm:derangement-gamma} into the Hilbert series:
\[
\hilb(A_\pi, q)
=\sum_{k=0}^{n}e_k(\pi)(1+q)^{n-k}
\sum_{i=0}^{\lfloor k/2\rfloor}
\xi_{k,i}q^i(1+q)^{k-2i}.\]
Combining the powers of $1+q$ and re-indexing the sum of $\xi_{k,i}$ gets us the desired formula.
Since $e_k(\pi)\ge0$ and $\xi_{k,i}\ge0$, every $\gamma_i(\pi)$ is nonnegative.
\end{proof}

\section{Equivariant Hilbert series}\label{sec:equivariant-hilbert}
Associated with each tuple $\pi$ are two natural groups acting on $A_\pi$.
 The smaller of the groups is $H_\pi:= \symm_{\pi_1}\times\symm_{\pi_2}\times \cdots \times \symm_{\pi_n},$   
which permutes the elements within each color class $E_i$ independently.
The larger group also permutes color classes of equal size among themselves. 
We denote the multiplicity of each value $p\in \pi$ as
$m_p := \#\{i: \pi_i=p\}$. Define  the \emph{$\pi$-symmetry group} as the product of wreath products
\[G_\pi:=\symm_{m_2}[\symm_2]\times \symm_{m_3}[\symm_3]\times \cdots.\]
Here, each $\symm_{m_p}[\symm_p]$ has a base group $\symm_p^{m_p}$ acting inside the color classes of size $p$, and the top group $\symm_{m_p}$ permutes these color classes. 
Each $g \in G_\pi$ carries color classes to color classes of the same size, so it induces a permutation $\sigma_g \in \symm_n$ of the indices, determined by 
$g(E_i) = E_{\sigma_g(i)}$ for all $i\in [n]$. 
The assignment $g \mapsto \sigma_g$ is a group homomorphism $G_\pi \to \symm_n$ with kernel $H_\pi$ and image the subgroup $\prod_p \symm_{\{i\,:\,\pi_i = p\}}$ of permutations preserving $\pi$.

\begin{example} When $\pi=(3,3,2,2,2,2)$, the ground set is
$E=\{1,\bar{1},\bar{\bar{1}},
2,\bar{2},\bar{\bar{2}},
3,\bar{3},4,\bar{4},5,\bar{5},6,\bar{6}\}$,
permuted by these two nested groups $H_\pi < G_\pi$: 
\begin{align*}
H_\pi 
&= \symm_{\{1,\bar{1},\bar{\bar{1}}\}} 
\times  \symm_{\{2,\bar{2},\bar{\bar{2}}\}}
\times  \symm_{\{3,\bar{3}\}}
\times  \symm_{\{4,\bar{4}\}}
\times  \symm_{\{5,\bar{5}\}}
\times  \symm_{\{6,\bar{6}\}}\\
&\cong \symm_3 \times \symm_3 \times \symm_2 \times \symm_2 \times \symm_2 \times \symm_2\\
& \\
G_\pi&=\symm_2[\symm_3] \times \symm_4[\symm_2]
\end{align*}
where $\symm_2[\symm_3]$ and $\symm_4[\symm_2]$
permute
$\{1,\bar{1},\bar{\bar{1}},
2,\bar{2},\bar{\bar{2}}\}$
and $\{3,\bar{3},4,\bar{4},5,\bar{5},6,\bar{6}\}$
independently.
\end{example}

Both groups $H_\pi$ and $G_\pi$ act on the ground set $E = E_1 \sqcup \cdots \sqcup E_n$, preserving the $\pi$-colored sets $\cS$, and permuting the variables of the multipermutohedral Chow ring $\{x_S:S\in \cS\setminus \{\emptyset\}\}\cup \{y_i: i\in [n]\}$.

\begin{lemma}\label{lem:stable-under-action}
     The group $G_\pi$ acts via graded ring automorphisms on $A_\pi$, and permutes the monomial basis $\fy$ and each graded subset $\fy^k$. Thus,  the $\Z G_\pi$-module structure on $A_\pi$ and each of its homogeneous components $A^k$ lifts to $G_\pi$-permutation representations.  
\end{lemma}

\noindent 
For $g \in G_\pi$ with induced permutation $\sigma_g$, the action on $R$ is given by
\[g \cdot x_S = x_{g(S)} \quad \text{for} \quad S \in \cS\setminus \{\emptyset\} \qquad  \text{and} \qquad g \cdot y_i = y_{\sigma_g(i)} \quad \text{for} \quad i \in [n].\]

\begin{proof}
We first show that the action of $G_\pi$ on the variables of $R$ preserves the defining ideal $I+J$. Let $g\in G_\pi$, and let $\sigma_g\in \symm_n$ be the induced permutation of the color classes. 
Since $g$ preserves the color classes up to permutation, it induces an automorphism of the poset 
$\cS$. In particular, $S$ and $T$ are incomparable if and only if $g(S)$ and $g(T)$ are incomparable, so $g(I) = I$. Similarly, 
the action of $g$ satisfies
$g\cdot\vartheta_{i_a}=\vartheta_{g(i_a)}$, so that $g(J)=J$. Hence, the action of $G_\pi$ descends to the ring $A_\pi$.
It remains to show that this action permutes the monomial basis $\fy$. Consider the action of $g$ on $a\in \fy$:
\[
g\cdot a =\prod_{i=1}^{\ell}x_{g(S_i)}^{f_i}
 \prod_{j\in Z}y_{\sigma_g(j)} =\prod_{i=1}^{\ell}x_{g(S_i)}^{f_i}
 \prod_{j\in\sigma_g(Z)}y_j.
\]
Because $g$ preserves containment and cardinalities, the action of $g$ sends flags to flags. 
Moreover,
$|g(S_i)\setminus g(S_{i-1})|=|S_i\setminus S_{i-1}|$, so every exponent $f_i$ remains admissible. 
Lastly, the zero set of $g(S_\ell)$ is $\sigma_g(\mathring{S_\ell})$; thus, we still have that $\sigma_g(Z)\subseteq\sigma_g (\mathring{S_\ell})$. 
Therefore $G_\pi$ preserves the basis $\fy$. 
 
We can also see that the action of $G_\pi$ on an $\fy$ monomial preserves degree because it leaves all exponents unchanged and $|\sigma_g(Z)|=|Z|$. Consequently, each $\fy^d$ is $G_\pi$-stable, and each graded component $A^d$ is a permutation representation with basis $\fy^d$. 
\end{proof}

For the remainder of Sections \ref{sec:equivariant-hilbert} and \ref{sec:equivariant-maps}, we work over $\C$, writing $A_\pi$ for $A_\pi\otimes_{\Z}\C$. The monomials $\fy$ still form a permutation basis of this complex representation.

\subsection{$H_\pi$-equivariant Hilbert series} \label{sec:h_pi}
Recall that $H_\pi = \symm_{\pi_1}\times\cdots\times \symm_{\pi_n}$ acts on $A_\pi$ by independently permuting the elements of each color class $E_i$.
For each $i \in [n]$, 
let $V_i := \C[E_i]$ be the defining permutation module of $\symm_{\pi_i}$, regarded as an $H_\pi$-representation on which the other factors act trivially. 
For each $F \subseteq [n]$, let
\[V_F := \C[\{S \in  \cS : \uS = F\}].\]
We use the convention that $V_\emptyset$ is the one-dimensional trivial representation.
Recall that a $\pi$-colored set with underlying set $F$ is a choice of one element of $E_i$ for each $i \in F$. Hence, 
$V_F\cong\bigotimes_{i\in F}V_i$ and the dimension of $V_F$ is computed by 
$\prod_{i\in F}\pi_i$.

For $0\leq k \leq n$, define the permutation representation on the $\pi$-colored sets whose underlying sets have cardinality $k$ as $\cV_k(\pi) := \bigoplus_{F\in \binom{[n]}{k}} V_F$. Its dimension is the sum of the dimensions of $V_F$, which is given by $e_k(\pi).$
Thus, $\mathcal V_k(\pi)$ is an $H_\pi$-representation lifting the elementary symmetric polynomial.
We recall the following definition.

\begin{definition}\label{def:rep-ring}
For a finite group $G$, the {\it representation ring} $\cR(G)$ or its {\it ring of virtual characters} is a subring of the space of class functions $\{f: G \rightarrow \C\}$ with pointwise addition and multiplication.  If $G$ has irreducible complex representations $V_1,\ldots,V_c$, then $\cR(G)$ is the free $\Z$-submodule with $\Z$-basis $[V_1],\ldots,[V_c]$, and any $G$-representation $V \cong \bigoplus_{i=1}^c {V_i}^{\oplus m_i}$ gives an element $[V]=\sum_{i=1}^c m_i[V_i]$ in $\cR(G)$.
Multiplication in $\cR(G)$ corresponds to tensor
products:  $[V] \cdot [V']:=[V \otimes_\C V']$.

The map  $\dim:\cR(G) \rightarrow \Z$ which sends $[V]$ to its dimension is a ring homomorphism.
A finite-dimensional $\mathbb{N}$-graded $G$-representation $V=\bigoplus_d V^d$ has graded character 
$[V](q):=\sum_{d\geq 0}[V^d]q^d$ inside of $\cR(G)[q].$
Grading tensor products of $G$-representations $V,W$  in the usual way by setting
$(V\otimes W)^d:=\bigoplus_{i+j=d} V^i \otimes W^j,$
we have that $[V\otimes W](q)=[V](q)[W](q)$. 
The dimension map extends coefficient-wise to a ring homomorphism 
$\dim: \cR(G)[q] \to \Z[q]$ which sends 
$[V](q) \mapsto \sum_d \dim [V^d] q^d.$
\end{definition}

Let $\cR(H_\pi)$ denote the representation ring of $H_\pi$.
Since the multipermutohedral Chow ring is a finite-dimensional graded $H_\pi$-representation, define the \emph{$H_\pi$-equivariant Hilbert series} 
\[\hilb_{H_\pi}(A_\pi, q) := [A_\pi](q)=\sum_{d\geq 0} \left[ A^d \right] q^d \in \cR(H_\pi)[q],\] where $[\,\cdot\,]$ denotes the class in $\cR(H_\pi)$. 
With this, we generalize the Hilbert series found in Theorem \ref{thm:hilbert} to an $H_\pi$-equivariant form. 

\begin{corollary}\label{cor:h_hilbert}
The $H_\pi$-equivariant Hilbert series of the multipermutohedral Chow ring is
    \[\hilb_{H_\pi}(A_\pi, q) = \sum_{k=0}^n [\mathcal{V}_k(\pi)]  (1+q)^{n-k} d_k(q) \,\, \in \cR(H_\pi)[q]. \]
\end{corollary}

\begin{proof}
By Lemma \ref{lem:stable-under-action}, each graded piece $A^d$ has an $H_\pi$-stable basis $\fy^d$. 
Fix a monomial type $\type(a) = (\underline{\cF}, f_\ast, Z)$ where $\underline{\cF} = (\underline{S_1}, \ldots, \underline{S_\ell})$. Let $F:=  \underline{S_\ell}$. 
The action of $H_\pi$ permutes the $\pi$-colored sets, but fixes the type of any monomial in $\fy$. 
Thus, the span of monomials with $\type(a)$ is isomorphic to $V_F$. Each $V_F$ contributes 
$[V_F]\,q^{f_1+\cdots+f_\ell+|Z|}$ to the Hilbert series.
The proof of Theorem \ref{thm:hilbert} computes the equivariant series, with each weight \[e_k(\pi) = \sum_{|F| = k}\dim V_F \qquad \text{replaced by} \qquad [\cV_k(\pi)] = \sum_{|F|=k}[V_F].\]
Making this substitution gives the desired result. \qedhere

\end{proof}

\subsection{$G_\pi$-equivariant Hilbert series}\label{sec:frob_series}
We now consider the action of $G_\pi$ in the 
special case that $\pi$ is uniform, $\pi=(p)^n$. Write the $\pi$-symmetry group $G_{\pi}$ as $\Gpn := \symm_n[\symm_p]$. These form a tower of groups
\[
1=G^{(p)}_{0}
< G^{(p)}_{1}
< G^{(p)}_{2}
<\cdots.
\]

Consider the ring of graded complex representations of this tower of groups, with grading variable $q$, denoted by $\Lambda^{(p)}[q] := \bigoplus_{n=0}^\infty \cR\left(\Gpn\right)[q]$. This ring is endowed with an external induction product 

\begin{align*}
    \cR\left(G^{(p)}_{n_1}\right) \times \cR\left(G^{(p)}_{n_2}\right)  &\longrightarrow \cR\left(G^{(p)}_{n_1+n_2}\right) \\
    ( \chi_1 , \chi_2 ) &\longmapsto \chi_1 \otimes \chi_2 \uparrow_{G^{(p)}_{n_1} \times G^{(p)}_{n_2}}^{G^{(p)}_{n_1+n_2}},
\end{align*}
whose image we write as $\chi_1\cdot \chi_2$.  One can check that, since
$\left[G^{(p)}_{n_1+n_2}: G^{(p)}_{n_1}\times G^{(p)}_{n_2}\right]
=\dfrac{(n_1+n_2)!}{n_1! n_2!}$, we have   
\[\dim(\chi_1\cdot\chi_2)
=\binom{n_1+n_2}{n_1}\dim(\chi_1)\dim(\chi_2).
\]
Consequently, the dimension maps from Definition \ref{def:rep-ring} give rise to a ring homomorphism on the subring of $\Lambda^{(p)}[q][[z]]$ consisting of series whose coefficient of $z^n$ lies in $\cR(\Gpn)[q]$ given by
\[
\dim\colon
\sum_{n=0}^{\infty}\chi_n z^n
\longmapsto
\sum_{n=0}^{\infty}\dim(\chi_n)\frac{z^n}{n!}
\in\mathbb Q[q][[z]].
\]

By Lemma \ref{lem:stable-under-action}, the action of $\Gpn$ permutes the monomial basis  $\fy$. 
 We study the graded character of this action, written $\hilb_{\Gpn}(A_{(p)^n}, q)$, an element of $\cR(\Gpn)[q]$ through its generating function
$\sum_{n=0}^\infty \hilb_{\Gpn}(A_{(p)^n},q)z^n$, which lies in $\Lambda^{(p)}[q][[z]].$

We will need two particular series in $\Lambda^{(p)}[q][[z]]$.
Let $\tau_n$ be the class of the trivial representation in $\cR(\Gpn)$ and
let $\omega_{n} := \C[\{S\in \cS: |S| = n\}]$ be the class in $\cR(\Gpn)$ of the
permutation module on the maximal-size $\pi$-colored sets.  
Since a maximal $\pi$-colored set is a choice of one element from each of the $n$ color classes, the dimension of  $\omega_n$ is   $p^n$.
Then define in $\Lambda^{(p)}[q][[z]]$ these two series: 
\begin{align*}
T(z)&:= \sum_{n=0}^\infty \tau_{n} z^n \quad \left( \overset{\dim}{\longmapsto} e^z\right)\\
\Omega(z)&:= \sum_{n=0}^\infty \omega_{n} z^n
\quad  \left( \overset{\dim}{\longmapsto} e^{pz} \right) .
\end{align*}

\begin{theorem}\label{thm:frob}
    The graded equivariant Hilbert series of $A_{(p)^n}$ under the action of $\Gpn$  has this generating function in $z$, lying in $\Lambda^{(p)}[q][[z]]$:
    \[ \sum_{n\geq 0} \hilb_{\Gpn}(A_{(p)^n}, q) z^n  = \frac{(1-q)T(qz)T(z)}{\Omega(qz) - q\Omega(z)}. \]
\end{theorem}

\begin{proof}
Let $a\in \fy$ be a monomial of type $(\underline{\cF}, f_\ast, Z)$ and jump type $\alpha = (\alpha_1,\dots,\alpha_\ell)$, and set $\nu = (\nu_1,\nu_2)$ with $\nu_1 = |Z|$ and $\nu_2 = |\mathring{S_\ell} \setminus Z|$, so that $|\alpha| + \nu_1 + \nu_2 = n$.

By Lemma \ref{lem:stable-under-action}, we know that the action of $\Gpn$ preserves the jump type, the exponents $f_\ast$ and the pair $(\nu_1, \nu_2)$. 
Conversely, because $\Gpn$ acts transitively on the maximal $\pi$-colored sets and induces every permutation of the underlying indices, any two basis monomials with the same jump type, exponent sequence, and $(\nu_1,\nu_2)$ belong to the same orbit.
The stabilizer of a monomial of this type lies in
\[G^{(p)}_{\alpha_1}\times\cdots\times G^{(p)}_{\alpha_\ell}\times G^{(p)}_{\nu_1}\times G^{(p)}_{\nu_2},\] 
where the $i$-th block contributes a choice of one element from each of its $\alpha_i$ color classes, which is the data recorded by $\omega_{\alpha_i}$, while the last two blocks act trivially. Hence the span of the $\Gpn$-orbit of $a$ is the induction product $\omega_{\alpha_1}\cdots\omega_{\alpha_\ell}\cdot\tau_{\nu_1}\cdot\tau_{\nu_2}$.

For a fixed $n$, the Hilbert series of the ring $A_{(p)^n}$ as a representation of $G_n^{(p)}$ is
\[\hilb_{\Gpn}(A_{(p)^n}, q) = \sum_{(\alpha, \nu) \models n} \tau_{\nu_1} q^{\nu_1} \cdot \tau_{\nu_2} \cdot \prod_{i=1}^\ell (q+q^2+\dots+q^{\alpha_i-1}) \omega_{\alpha_i},\]
summed over all $\ell \ge 0$, all $\alpha \in \mathbb Z_{\ge2}^{\ell}$ and all $\nu \in \mathbb Z_{\ge0}^{2}$ with $|\alpha| + \nu_1 + \nu_2 = n$. 
Summing over $n$ with weight $z^n$ makes the right-hand side factor as
\[\sum_{\nu_1 \geq 0} \tau_{\nu_1}(qz)^{\nu_1} \sum_{\nu_2\geq 0} \tau_{\nu_2} z^{\nu_2} \sum_{\ell\geq 0} \prod_{i=1}^{\ell} \sum_{\alpha_i\geq 2} \frac{q-q^{\alpha_i}}{1-q}  z^{\alpha_i} \omega_{\alpha_i}.\]
By the same computation as in the proof of Theorem \ref{thm:hilbert}, with $\omega_m z^m$ in place of $z^m/m!$, this becomes \[\displaystyle \frac{(1-q)T(qz)T(z)}{{\Omega(qz)} - q{\Omega(z)}} .\qedhere\]

\end{proof}

\begin{remark}\label{remark:stembridge-frob}
Applying the dimension homomorphism to the identity in Theorem \ref{thm:frob} recovers the exponential generating function from Remark \ref{remark:non-equivariant-uniform},
\[
\sum_{n=0}^{\infty}\hilb(A_{(p)^n},q)\frac{z^n}{n!}
=\frac{(1-q)e^{z(1+q)}}{e^{pqz}-qe^{pz}},
\]
since $\dim T(z) = e^z$ and $\dim\Omega(z) = e^{pz}$.
When $p=2$, Theorem \ref{thm:frob} also recovers Stembridge's character-valued generating function for the cohomology of the toric variety associated with the type $B$ (equivalently, type $C$) Coxeter fan \cite[Theorem 7.6]{stemb94}. 
\end{remark}

\section{Equivariant palindromicity and unimodality} \label{sec:equivariant-maps}

Recall from the introduction that palindromicity and unimodality admit two equivariant refinements, one at the level of representations and a stronger one at the level of permutation bases. In this section, we establish both refinements of palindromicity for $G_\pi$. 
For unimodality, we construct $G_\pi$-equivariant linear injections and exhibit an obstruction to realizing them by injections of permutation bases. 
Restricting to $H_\pi$ allows us to construct injections of basis monomials.

\begin{theorem}\label{thm:g_bijection}
    For every $\pi$, there exists a family of $G_\pi$-equivariant bijections $\beta: \fy^d    \overset{\sim}{\longrightarrow}  \fy^{n-d}$ for $d < \frac{n}{2}$.
\end{theorem}

\begin{proof}
Define a map $\beta:\fy\to\fy$ 
by
\[\beta\left(\prod_{i=1}^\ell x_{S_i}^{f_i} \prod_{j\in Z} y_j \right) = \prod_{i=1}^\ell x_{S_i}^{\alpha_i-f_i} \prod_{j\in \mathring{S_\ell}\setminus Z} y_j.\]
It is clear that $\beta$ is well-defined and an involution, since
$0<\alpha_i-f_i<\alpha_i$. 
For a monomial $a\in \fy^d$, we have 
\[\deg(\beta(a)) = |\mathring{S_\ell}| - |Z| + \sum_{i=1}^\ell \left(\alpha_i - f_i\right) = n-|S_\ell| - |Z| + |S_\ell| - \sum_{i=1}^\ell f_i = n-d.\]
Hence, $\beta$ restricts to a bijection $\fy^d\xrightarrow{\sim}\fy^{n-d}$.

Any $g\in G_\pi$ preserves jump type and cardinalities. We also have that the induced permutation $\sigma_g$ is such that 
$\sigma_g(\mathring{S_\ell}\setminus Z)
=\mathring{g(S_\ell)}\setminus\sigma_g(Z).$
It follows that $\beta(g\cdot a)=g\cdot\beta(a)$, and thus we can conclude that  $\beta$ is $G_\pi$-equivariant.
 \qedhere

\end{proof}

\subsection{$G_\pi$-equivariant unimodality}
Recall that the collection of flags of $\pi$-colored sets that can be the support of an $\fy$ monomial is
\[\bF = \{\emptyset = S_0 \subsetneq S_1 \subsetneq \cdots \subsetneq S_\ell : S_i\in \cS,\, |S_i\setminus S_{i-1}|> 1, \, i \in [\ell]\}.\]
For each flag $\cF \in \bF$, let $A_\cF$ be the subspace of $A_\pi$ spanned by monomials with support $\cF$:
\[A_{\cF} := \spn_\C\{a\in \fy : \supp(a) = \cF\}.\]
Since the fibers $\supp^{-1}(\cF)$ partition all $\fy$ monomials, the entire multipermutohedral Chow ring can be decomposed as a direct sum 
$A_\pi = \bigoplus_{\cF\in \bF} A_{\cF}$.
The monomials in $\supp^{-1}(\cF)$ can be ordered by division to form a divisor lattice. 
Formally,  for two monomials $a, b\in \supp^{-1}(\cF)$, we say that $a\leq b$ if $a$ divides $b$. 
To draw the distinction between the module $A_\cF$ and the monomials $\supp^{-1}(\cF)$, we will refer to $\supp^{-1}(\cF)$ as a poset.

\begin{lemma}\label{lemma:symmetric-degrees}
For any flag $\cF\in \bF$ of length $\ell$, the degrees of the monomials in  $A_{\cF}$ form a symmetric interval $[\ell,n-\ell]$ within the degree range $[0,n]$ of
the ring $A_\pi$.
\end{lemma}
\begin{proof}
We do this by considering the poset $\supp^{-1}(\cF)$.
The minimal element must divide all monomials with support $\cF$ and thus must be  $x_{S_1}x_{S_2}\dots x_{S_\ell}$.
The maximal element in this poset is $\prod_{i=1}^\ell x_{S_i}^{\alpha_i-1}\prod_{j\in \mathring{S_\ell}} y_j$. 
 The minimal element has degree $\ell$ and the maximal degree monomial is of degree $n-\ell$, as shown in Lemma \ref{lem:top-degree}.
\end{proof}

Given an $\fy$ monomial, we denote $\kappa := |\mathring{S_\ell}|$.
For brevity, within a fixed subspace $A_{\cF}$, we re-index the $y$ variables, writing $y_j$ for $j=1, \ldots, \kappa$, rather than $y_j$ for $j\in \mathring{S_\ell}$. Additionally, for each $\fy$ monomial $\prod_{i=1}^\ell x_{S_i}^{f_i}\: \prod_{j\in Z} y_j$, we introduce 
\[\delta_j := \begin{cases}
    1 &j\in Z \\
    0 &j\not\in Z
\end{cases}\]
for all $j\in [\kappa]$ in order to rewrite $\fy$ monomials as $\prod_{i=1}^\ell x_{S_i}^{f_i} \: \prod_{j=1}^\kappa y_j^{\delta_j}$.
We construct $G_\pi$-equivariant injections using Lefschetz maps on monomial complete intersections. We recall the classical result.

\begin{theorem}[\cite{stanley-weyl}] \label{thm:lefshetz}
    For any $d_1, \ldots, d_n \in \Z_{+}$ and any characteristic $0$ field $k$, the algebra $K= k[x_1, \ldots, x_n]/\langle x_1^{d_1}, \ldots, x_n^{d_n}\rangle$ has the strong Lefschetz property. 
    In particular, the linear form $L=x_1+\cdots+x_n$ is a strong Lefschetz element: multiplication by $L^j$ has full rank between every pair of graded pieces $K^i \to K^{i+j}$ for all $i \geq 0, j \geq 1$. 
 \end{theorem}

\begin{definition}
For each flag $\cF \in \bF$, define the monomial complete intersection $K_\cF=P/M$ which is the quotient of the polynomial ring in $\ell+\kappa$ variables $P:=\C[x_i, y_j]_{\substack{1 \leq i \leq \ell,\\ 1 \leq j \leq \kappa}}$ by $M$, the ideal generated by the $\ell+\kappa$ variable powers $\{ x_i^{\alpha_i-1} \}_{1\leq i \leq \ell}$
and $\{ y_j^2\}_{1 \leq j \leq \kappa}$.
Define $\phi_\cF$ to be the degree-shifting isomorphism of graded vector spaces defined as follows:

\begin{align*}
    A_{\cF}&\overset{\phi_\cF}{\longrightarrow} K_\cF \\
    \prod_{i=1}^\ell x_{S_i}^{f_i}\: \prod_{j=1}^\kappa y_j^{\delta_j}
    &\overset{\phi_\cF}{\longmapsto}
    \prod_{i=1}^\ell x_{i}^{f_i-1}\: \prod_{j=1}^\kappa y_j^{\delta_j}.
\end{align*}
\end{definition}

Note that the top degree of $K_\cF$ is $n-2\ell$.
The strong Lefschetz element of $K_\cF$ is denoted with $L_\cF := (x_1+\cdots+x_\ell+y_1+\cdots+y_\kappa)$.

\begin{theorem}\label{thm:g_unimodal}
    For every $\pi$, there exists a family of $G_\pi$-equivariant injections $\lambda_G: A^d  \hookrightarrow  A^{d+1}$ for $d < \frac{n}{2}$.
\end{theorem}

\begin{proof}
Fix $0 \leq d <\frac{n}{2}$. On each summand $A_\cF$ of $A_\pi$, define  the degree-raising linear map
 \[\lambda_G:=\phi_\cF^{-1}\circ(\times L_\cF)\circ\phi_\cF.\]
 For a supporting flag $\cF$ of length $\ell$, the isomorphism $\phi_\cF$ identifies the degree-$d$ piece of $A_\cF$ with the degree-$d-\ell$ piece of $K_\cF$. 
 Since its top degree is $n-2\ell$ and
$d-\ell<\frac{n-2\ell}{2}$, 
the strong Lefschetz property of $K_\cF$ implies that multiplication by $L_\cF$ is injective in degree $d-\ell$ whenever $d\geq\ell$. For $d<\ell$, the degree-$d$ piece of $A_\cF$ is zero.
Taking the direct sum over all supporting flags gives a linear injection $\lambda_G: A^d\hookrightarrow A^{d+1}$.

The action of $g\in G_\pi$ carries $A_\cF$ onto $A_{g(\cF)}$
and induces the corresponding relabeling of variables in the complete intersections $K_\cF$ and $K_{g(\cF)}$. Under this relabeling, $L_\cF$ is sent to $L_{g(\cF)}$. Thus, the Lefschetz element commutes with the group action, and so does $\lambda_G$. \qedhere

\end{proof}

The degree-raising linear map $\lambda_G$ need not send $\fy$ monomials to $\fy$ monomials.
In fact,  often no choice of $G_\pi$-stable bases admits a $G_\pi$-equivariant injection of sets from degree zero to degree one.

\begin{proposition}\label{prop:no-fixed}
The following are equivalent:
\begin{enumerate}
    \item Every value appearing in $\pi$ occurs at least twice.
    \item There exists $g$ in $G_\pi$ fixing no elements of $\fy^1$.
    \item There exists $g \in G_\pi$ that fixes no element of any $G_\pi$-stable basis of $A^1$.
    \item There is no $G_\pi$-equivariant injection of sets from any $G_\pi$-stable basis of $A^0$ into any $G_\pi$-stable basis of $A^1$.
\end{enumerate}

\end{proposition}
\begin{proof} 
We will proceed by establishing the following implications
\((1)\Rightarrow(2)\Rightarrow(3)\Rightarrow(4)\Rightarrow(1)\).

For each value $p$ appearing in $\pi$, list the indices $i$ for which $\pi_i=p$ as $i_1<\cdots<i_{m_p}$. 
Let $E^{(p)}:=\bigsqcup_{j=1}^{m_p}E_{i_j}$  and write \(E_{i_j}=\{(i_j)_a:1\leq a\leq p\}\). Define $g\in G_\pi$ by prescribing its action on each $E^{(p)}$  as the cycle
\[
g|_{E^{(p)}}=
\left(
(i_1)_1\cdots(i_{m_p})_1\,
(i_1)_2\cdots(i_{m_p})_2\,
\cdots\,
(i_1)_p\cdots(i_{m_p})_p
\right).
\]
Suppose that every value of $\pi$ occurs at least twice. For each value $p$ that appears in $\pi$, its multiplicity is $m_p\geq 2$. 
By construction, $g$ cyclically permutes the color classes indexed by $\{i_1,\ldots, i_{m_p}\}$, and hence fixes no $y_i$. 
Moreover, each $E^{(p)}$ is a single $\langle g\rangle$-orbit of size $pm_p$.
If $g(S)=S$ and $S\cap E^{(p)}\ne\emptyset$, 
then $S$ must contain the entire $\langle g\rangle$-orbit $E^{(p)}$, which cannot happen if $S$ is a $\pi$-colored set. Hence, no element of $\fy^1$ is fixed.

Now, suppose condition $(2)$ holds.
Since $g$ acts without fixed points on the permutation basis $\fy^1$, its trace on $A^1$ is zero.
Since the character of a representation is independent of the choice of basis, $g$ fixes no element of any $G_\pi$-stable basis of $A^1$. 

Now, assume condition $(3)$ holds.
Since $A^0=\C\cdot 1$ is the trivial representation, any 
$G_\pi$-equivariant injection of sets from a basis of $A^0$ into a 
$G_\pi$-stable basis of $A^1$ must send its unique element to an element fixed by $G_\pi$. 
Since there are no fixed elements, there is no $G_\pi$-equivariant injections of sets.

Finally, suppose that $(1)$ does not hold and some value $\pi_i$ occurs exactly once.
It follows that every element of $G_\pi$ preserves $E_i$, and hence fixes $y_i\in \fy^1$. 
The map
\[
\fy^0\hookrightarrow\fy^1,
\qquad 1\mapsto y_i
\]
is therefore a $G_\pi$-equivariant injection of sets. This contradicts $(4)$, proving $(4)\Rightarrow(1)$.  \qedhere

\end{proof}

\begin{example}
\label{ex:coxeter-element-example}
 The element $g$ constructed in the proof of Proposition \ref{prop:no-fixed} is the multipermutohedral analogue of a Coxeter element. For each value $p$ appearing in $\pi$, its restriction to $E^{(p)}$ is a single cycle of length $p\cdot m_p$, where $m_p$ is the multiplicity of $p$ in $\pi$. 

When $\pi=(2)^n$ with $E=\{1,\bar{1}, \ldots, n, \bar{n}\}$, the group $G_\pi = \symm_n[\symm_2]$ is the Coxeter group of type $B_n$, the action $g$ defined in the proof is the $2n$-cycle
\[1 \mapsto 2 \mapsto \cdots \mapsto n \mapsto \bar 1 \mapsto \bar 2 \mapsto \cdots \mapsto \bar n \mapsto 1.\]
Thus, already for $\pi=(2,2)$, there is no $G_\pi$-stable basis of $A^1$ containing a $G_\pi$-fixed element. 
\end{example}

\begin{remark}
By Proposition \ref{prop:no-fixed}, a $G_\pi$-equivariant injection $\fy^0\into \fy^1$ exists precisely when some value of $\pi$ occurs exactly once. 
For instance,  when $\pi=(2,2,3)$, the map $1\mapsto y_3$ is such an injection. 
Together with Theorem \ref{thm:g_bijection}, this gives $G_\pi$-equivariant injections in every degree below the middle for this tuple. 

However, this condition is insufficient in general. 
For $\pi=(2,2,2,3)$, the element 
$g$ constructed in the proof of Proposition \ref{prop:no-fixed} fixes no nonempty $\pi$-colored set; however, the induced permutation $\sigma_g=(1\,2\,3)(4)$ fixes $y_4$ but no degree-two $\fy$ monomial, precluding a 
$G_\pi$-equivariant injection  $\fy^1\hookrightarrow\fy^2$.
\end{remark}

\subsection{$H_\pi$-equivariant maps}
The basis-level injections become available once we restrict to the subgroup $H_\pi$.
We construct $H_\pi$-equivariant injections between $\fy$ monomials, adapting techniques of \cite[Theorem 1.1]{ANR}.

For integers $i\leq j$, we write $[i,j]:= \{i, i+1, \ldots, j\} \subseteq \Z$. We also use  ${\bf 1}_Z \in\{0,1\}^{\mathring{S_\ell}}$ to mean the indicator vector of $Z\subseteq \mathring{S_\ell}$.
For a fixed supporting flag $\cF$, a monomial  is determined by the exponents and the set $Z$, giving the bijection:
    \begin{align*}
         \supp^{-1}(\cF) &\longleftrightarrow \left(\prod_{i=1}^\ell [1, \alpha_i-1]\right) \times \prod_{j\in \mathring{S_\ell}} [0, 1] \\
          \prod_{i=1}^\ell x_{S_i}^{f_i}\prod_{j\in Z} y_j &\longleftrightarrow \left((f_1, f_2, \dots, f_\ell), {\bf 1}_Z \right).        
    \end{align*}
With the divisibility
order on the left and the componentwise order on the right, this bijection is a poset isomorphism.

A \emph{symmetric chain decomposition (SCD)} of a graded poset $P$ of rank $r$ is a partition 
$  P = \bigsqcup_{i=1}^t C_i$
into \emph{saturated} chains $C_i$ that are \emph{symmetric} about the middle $r/2$.
It is a classical fact that every finite product of chains admits
an SCD.

For a fixed supporting flag $\cF$ of length $\ell$, the poset
$\supp^{-1}(\cF)$ is graded by
    $\rho(a) := \deg(a)-\ell$
and has rank $n-2\ell$ by Lemma~\ref{lemma:symmetric-degrees}.
Thus, a chain in $\supp^{-1}(\cF)$ is symmetric precisely when
the degrees of its minimal and maximal elements sum to $n$.
We use these decompositions to construct the desired injections.

\begin{theorem}\label{thm:h_equiv_maps}
    For every $\pi$, there exists a family of $H_\pi$-equivariant injections $\lambda_H: \fy^d  \hookrightarrow  \fy^{d+1}$ for $d < \frac{n}{2}$.
\end{theorem}

\begin{proof}
We follow the construction of \cite{ANR}.
First, we choose symmetric chain decompositions of the posets
$\supp^{-1}(\cF)$ that are compatible with the action of $H_\pi$.

Choose one supporting flag $\cF$ from each $H_\pi$-orbit
in $\bF$, and fix a symmetric chain decomposition of $\supp^{-1}(\cF)$. 
For any $h\in H_\pi$, transport this
decomposition to $\supp^{-1}(h(\cF))$ via the action of $h$.
Note that this is well-defined: 
if $h$ stabilizes $\cF$, then it fixes
each set $S_i$ in the flag, as well as every $y_j$. 
Thus, $h$ acts trivially on
$\supp^{-1}(\cF)$. Consequently, the transported decomposition
is independent of the choice of $h$.

Let $ a \in \fy^d$ and let $\cF = \supp(a)$.
By construction, $a$ belongs to a unique
chain $C$ in the chosen decomposition of $\supp^{-1}(\cF)$. We can express the elements of $C$ as
\[
C=\{c_\rho<c_{\rho+1}<\cdots<c_{n-\rho}\},
\]
where $\deg(c_j)=j$. If $a=c_d$, then
$\rho\le d<n/2$, so $d<n-\rho$. 
Hence $c_{d+1}$
exists, and we can define $\lambda_H(a):=c_{d+1}.$
This gives a well-defined degree-raising map
$\lambda_H:\fy^d\to\fy^{d+1}.$
This map is injective because distinct elements have distinct
successors within each chain, and the chains partition $\fy$.

To verify equivariance, let $h\in H_\pi$
and $a\in\fy^d$, and let $C$ be the chain containing $a$. 
By construction, $h(C)$ is a chain in the chosen
decomposition of $\supp^{-1}(h(\supp(a)))$.
Since $h$ preserves the divisibility order and degree,
it sends consecutive elements of $C$ to consecutive
elements of $h(C)$. Thus, if $a=c_d$, then $h(a)=h(c_d)$
has successor $h(c_{d+1})$, giving
\[
\lambda_H(h(a))=h(c_{d+1})=h(\lambda_H(a)).
\]
Therefore, $\lambda_H$ is $H_\pi$-equivariant.
\end{proof}

\begin{example}\label{ex:lattice}
 Let $n =7$, and consider the flag $\cF = \{S\}$ consisting of a single $\pi$-colored set $S$.
 Let $|S| = 5$ and $\mathring{S} = \{a, b\}$. 
    Then the poset $\supp^{-1}(\cF)$ 
    is the Cartesian product of the following chains: \[\{x_S, x_S^2,x_S^3,x_S^4\} \times \{1,y_a\} \times \{1,y_b\}.\]

 \begin{figure}[ht]
     \centering
        \begin{tikzpicture}
      [scale=.2,auto=left]
      \node (110) at (0, 0) {$x_{S}$};
      
      \node (210) at (-6,6) {$x_{S}^2$};
      \node (120) at (0,6) {$x_Sy_a$};
      \node (111) at (6, 6) {$x_Sy_b$};
      
      \node (310) at (-12, 12) {$x_S^3$};
      \node (220) at (-6, 12) {$x_S^2y_a$};
      \node (211) at (0, 12) {$x_S^2y_b$};
      \node (121) at (6, 12) {$x_Sy_ay_b$};
      
      \node (410) at (-18, 18) {$x_S^4$};
      \node (320) at (-12, 18) {$x_S^3y_a$};
      \node (311) at (-6, 18) {$x_S^3y_b$};
      \node (221) at (0, 18) {$x_S^2y_ay_b$};
      
      \node (420) at (-18, 24) {$x_S^4y_a$};
      \node (411) at (-12, 24) {$x_S^4y_b$};
      \node (321) at (-6, 24) {$x_S^3y_ay_b$};
      
      \node (421) at (-12, 30) {$x_S^4y_ay_b$};
      \foreach \from/\to in 
      {110/210,110/111, 110/120,  
      210/310, 210/211, 210/220, 
      120/121, 120/220, 
      111/211, 111/121,     
      310/410, 310/320, 310/311, 
      220/320, 220/221,
      211/311, 211/221, 
      121/221,
      410/420, 410/411,
      320/321, 320/420,
      311/321, 311/411,
      221/321,
      420/421, 411/421, 321/421}
        \draw (\from) -- (\to);

       \node (100) at (30, 0) {$x_{S}$};
      
      \node (200) at (24,6) {$x_{S}^2$};
      \node (110) at (30,6) {$x_Sy_a$};
      \node (101) at (36, 6) {$x_Sy_b$};
      
      \node (300) at (18, 12) {$x_S^3$};
      \node (210) at (24, 12) {$x_S^2y_a$};
      \node (201) at (30, 12) {$x_S^2y_b$};
      \node (111) at (36, 12) {$x_Sy_ay_b$};
      
      \node (400) at (12, 18) {$x_S^4$};
      \node (310) at (18, 18) {$x_S^3y_a$};
      \node (301) at (24, 18) {$x_S^3y_b$};
      \node (211) at (30, 18) {$x_S^2y_ay_b$};
      
      \node (410) at (12, 24) {$x_S^4y_a$};
      \node (401) at (18, 24) {$x_S^4y_b$};
      \node (311) at (24, 24) {$x_S^3y_ay_b$};
      
      \node (411) at (18, 30) {$x_S^4y_ay_b$};

    \draw[-] (100)--(110);
    \draw[-] (110)--(210);
    \draw[-] (210)--(310);
    \draw[-] (310)--(410);
    \draw[-] (410)--(411);
    
    \draw[-] (200)--(300);
    \draw[-] (300)--(400);
    \draw[-] (400)--(401);

    \draw[-] (201)--(301);

    \draw[-] (101)--(111);
    \draw[-] (111)--(211);
    \draw[-] (211)--(311);

    \end{tikzpicture}
     \caption{The Hasse diagram of $\supp^{-1}(\cF)$ on the left and a symmetric chain decomposition on the right.}
     \label{fig:lattice}
 \end{figure}
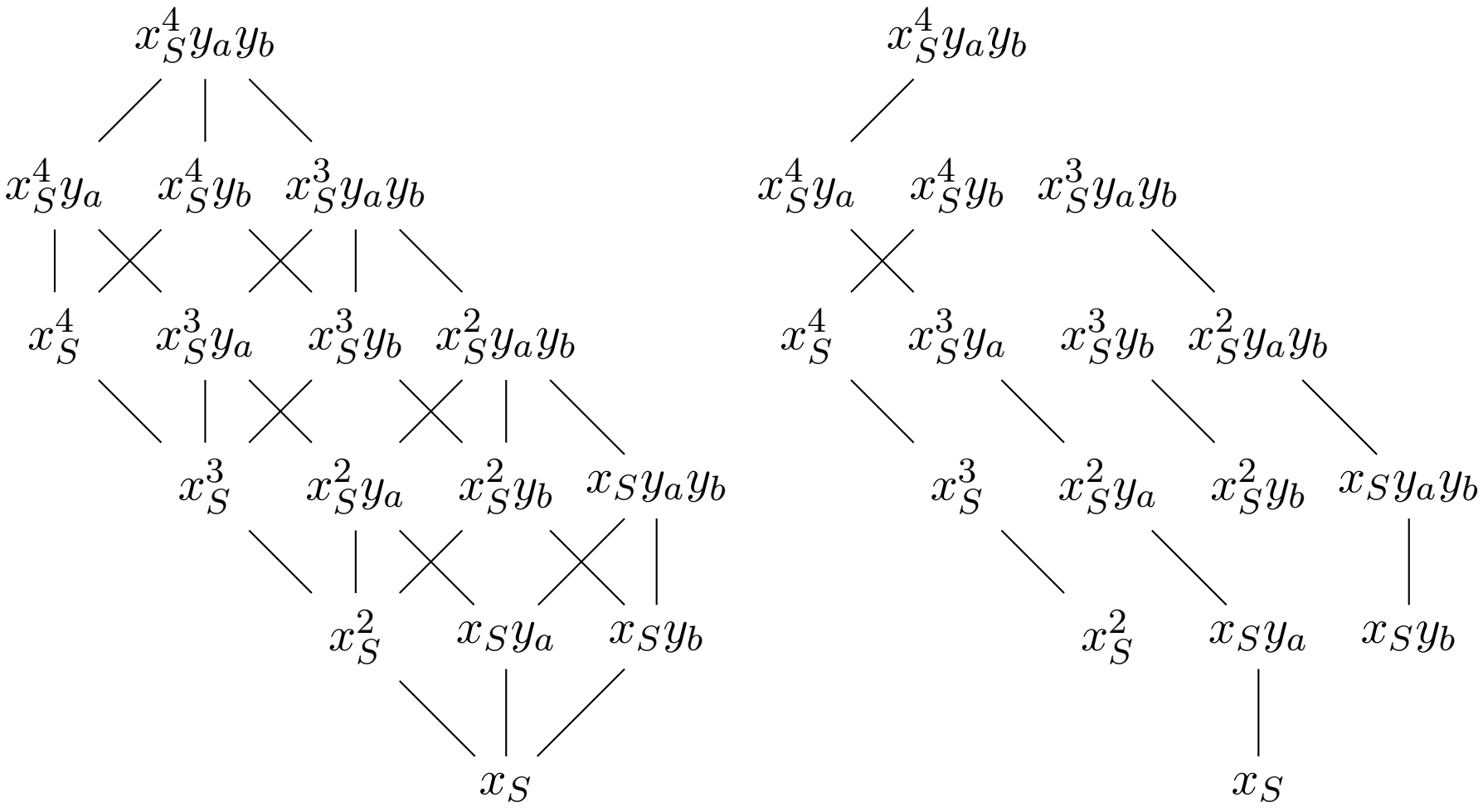

Let $\lambda_H$ be defined by the SCD shown in Figure \ref{fig:lattice}. That means $\lambda_H$ will send $x_Sy_a$ to the element $x_S^2y_a$. The map $\lambda_G$, on the other hand, maps
\[x_Sy_a \overset{\phi}{\longrightarrow} y_a 
\overset{\times L}{\longrightarrow} (x_S+y_a+y_b)y_a \simeq x_Sy_a + y_ay_b
\overset{\phi^{-1}}{\longrightarrow} x_S^2y_a +x_Sy_ay_b.\]

Now suppose $|E_a| = |E_b|$
and let $g \in G_\pi$ interchange the color classes $E_a$ and $E_b$.
Then $\lambda_G$ commutes with the action of such $g$, as evidenced by
\begin{align*}
    g(\lambda_G(x_Sy_a)) \simeq g(x_S^2y_a +x_Sy_ay_b)&= x_S^2y_b +x_Sy_ay_b \\ 
    \lambda_G(g(x_Sy_a)) = \lambda_G(x_Sy_b) &\simeq x_S^2y_b +x_Sy_ay_b.
\end{align*} 
Meanwhile, the map $\lambda_H$ does not:
\begin{align*}
    g(\lambda_H(x_Sy_a)) = g(x_S^2y_a)&= x_S^2y_b\\ 
    \lambda_H(g(x_Sy_a)) = \lambda_H(x_Sy_b) &= x_Sy_ay_b.
\end{align*}

One could use the same SCD construction to define $H_\pi$-equivariant bijections $\fy^k\to \fy^{n-k}$, say $\beta_H$. Using the SCD in Figure \ref{fig:lattice} once again, we get that this map does not commute with  the action $g\in G_\pi$ that swaps $E_a$ and $E_b$:
\[ g(\beta_H (x_Sy_a) ) = g(x_S^4y_a) = x_S^4y_b \qquad  \qquad \beta_H(g(x_Sy_a)) = \beta_H(x_Sy_b)=x_S^3y_ay_b.\]
The map $\beta$, as it is defined in Theorem \ref{thm:g_bijection}, maps $x_S y_a \to x_S^4 y_b$, which are incomparable in the poset of $\supp^{-1}(\cF)$.

\end{example}

\section{Further Questions}\label{sec:future}
Bouchet introduced \emph{delta-matroids} in \cite{bouchet-delta}, and their generalization -- \emph{multimatroids} -- in \cite{bouchet1}, which were studied subsequently in \cite{bouchet2, bouchet3, bouchet4}. 
A multimatroid is a triple $(U, \Omega, r)$ where $\Omega$ partitions a finite set $U$ into \emph{skew classes}, the \emph{subtransversals} $\mathcal{S}(\Omega)$ are the subsets meeting each skew class at most once, and $r:\mathcal{S}(\Omega) \to \Z_{\geq 0}$  satisfies
\begin{itemize}
    \item $r(\emptyset) = 0$;
    \item for any $A \in \mathcal{S}(\Omega)$ and $x  \in U \setminus A$, we have that $r(A)\leq r(A\cup \{x\})\leq r(A)+1$;
    \item for any $S, T\in \mathcal{S}(\Omega)$ with $S\cup T\in \mathcal{S}(\Omega)$, we have $r(S\cup T) + r(S\cap T) \leq r(S) + r(T)$;
    \item  for any $S \in \mathcal{S}(\Omega)$, any skew class $E_i \in \Omega$ with $E_i \cap S = \emptyset$, and any pair of distinct elements $x, y \in E_i$, either $r(S \cup \{x\}) - r(S) = 1$ or $r(S \cup \{y\}) - r(S) = 1$. 
\end{itemize}

The multipermutohedral construction is the multimatroid where $U=E$ and $\Omega$ is its partition  into color classes $(E_1, \ldots, E_n)$. All of this data is encoded by $\pi$.  
Subtransversals are exactly $\pi$-colored sets and, in our case, $r(A)=|A|$.
Thus, it is the multimatroid analogue of the Boolean matroid. It is natural to ask what can be shown when $r$ is an arbitrary multimatroid rank function.
\begin{question}
Can one associate to each multimatroid a Chow ring generalizing the multipermutohedral Chow ring and admitting an explicit monic Gr\"obner basis, and hence a Feichtner-Yuzvinsky-type monomial basis?
\end{question}

\appendix
\section{Proof of Theorem \ref{thm:grob_basis}} \label{appendix}
We prove Propositions \ref{prop:containment} and \ref{prop:buch}, 
thereby establishing Theorem \ref{thm:grob_basis}, which we recall here.

\begin{theorem}[Theorem \ref{thm:grob_basis}]
Let $\bG := \{g_{S,T}, g_{i, S}\}$ be the family of polynomials shown in Table \ref{table:grob_basis} indexed by distinct $S,T\in\cS$ and $i\in [n]$.  
Then with respect to 
any monomial ordering $\prec$, as defined above, the set $\bG$ forms a $\prec$-monic Gr\"obner basis for
the ideal $I+J$ that defines $A_\pi=R/(I+J)$.
\end{theorem}

\begin{table}[ht] 
\centering
\begin{tabular}{|c|c|c|}\hline
condition& $g_{i, S}$& $\init(g_{i,S})$
\\
on $(i, S)$ & & 
\\ \hline \hline && \\
$S=\emptyset$ & $y_i^2$ & $y_i^2$ 
\\ && \\ \hline && \\
$S\neq \emptyset$ and & $x_S y_i$ & $x_S y_i$\\
$i\in \underline{S} $ &  & \\
&& \\
\hline
\end{tabular}
\quad 
\begin{tabular}{|c|c|c|}\hline
condition & $g_{S, T}$& $\init(g_{S,T})$
\\ 
on $(S, T)$ &  &  \\ 
\hline \hline &&  \\
$S \not\subseteq T$ and & $x_S x_T$ & $x_S x_T$
\\
$T \not\subseteq S$ &  & \\
&& \\ \hline && \\
$S =\emptyset, T \neq \emptyset$  & $\displaystyle  \bigg( \sum_{\substack{U \in \cS: \\ U \supseteq T}} x_{U} \bigg)^{|T|}+\prod_{i\in \underline{T}} y_i$  
& $x_T^{|T|}$ \\
&& \\ \hline && \\
$\emptyset \neq S \subsetneq T$ & $\displaystyle x_{S} \bigg(\sum_{\substack{U \in \cS: \\ U \supseteq T}} x_{U} \bigg)^{|T| - |S|}+x_{S}\prod_{i\in (\underline{T}\setminus \underline{S})} y_i$
& $\displaystyle x_{S} x_{T}^{|T|-|S|}$ 
\\
&& \\ \hline
\end{tabular}
\end{table}

Define $x_\emptyset := 1$. We first record an observation that will be used repeatedly.

\begin{lemma}\label{lemma:unions}
    Let $S, T\in \cS$ with $T\not\subseteq S$. Then, in
    $R/I$ and also in the quotient $A_\pi=R/(I+J)$, we have 
    \[x_S\sum_{\substack{U\in \cS: \\ U\supseteq T}} x_U = x_S \sum_{\substack{U\in \cS: \\ U\supseteq S\cup T}}x_U,\] where the right side is $0$ when $S\cup T$ is not $\pi$-colored.
\end{lemma}

\begin{proof}
   If $S$ and $U$ are incomparable, $x_S x_U \in I$. 
   Moreover, since $T\subseteq U$ but $T\not\subseteq S$, we cannot have 
   $U\subseteq S$. 
   Thus, only those satisfying $U\supseteq S$ survive modulo $I$.
   These are precisely the terms indexed by $U\supseteq T\cup S $, and no such terms exist when $S\cup T$ is not itself $\pi$-colored.
\end{proof}

\begin{proposition}[Proposition \ref{prop:containment}]
 Inside $R$, the ideal generated by the set $\bG$ defined in Theorem \ref{thm:grob_basis} is $I+J$. 
\end{proposition}
\begin{proof}
The inclusion $I+J\subseteq \langle \bG \rangle $ follows directly: 
$I$ is generated by
$\{ g_{S, T}: S, T\text{ incomparable} \} \subseteq \bG$,
while $J$ is generated by 
$\{ g_{\emptyset, S}: S \in \cS \text{ with } |S|=1\}$.

We now show the reverse inclusion. 
Throughout, we assume  $S, T, U, V \in \cS$ in the index summations and use 
 $f \equiv g$ to mean equivalence modulo $I+J$ (i.e. $f-g \in I+J$).

First, we consider polynomials $g_{i,S}$. 
The linear relations of $J$ give 
$y_i \equiv -\sum_{S\ni i_a} x_S$, so, using distinct $i_a, i_b$,  we can write $y_i^2$ as
\[y_i^2 \equiv \left(\sum_{\substack{S\ni i_a}} x_S\right)\left( \sum_{\substack{ T\ni i_b}} x_T  \right).\] 

No $\pi$-colored set contains both $i_a$ and $i_b$ if $a \neq b$. Hence every $g_{i,\emptyset}=y_i^2$ lies in $I+J$.
Likewise, if $i\in \underline{S}$ for some $\pi$-colored set $S$, we can choose $i_a\notin S$ to get  $x_Sy_i \equiv -x_S \left(\sum_{\substack{T\ni i_a}} x_T \right)$.
As above, the set $S$ is incomparable with every $T$
in the sum, so each term $x_S x_T$ lies in $I+J$, and we can conclude that, for any $S\in \cS$, every generator $g_{i, S}$ in Table \ref{table:grob_basis} is in $I+J$. 

It remains to show $g_{S, T} \in I+J$ for $S\subsetneq T$. We proceed  by induction on $d:=|T|-|S|$.

\vskip.1in
\noindent
{\sf The case $d=1$.}
Let $T=S\cup\{i_a\}$ for some $i_a\in E_i$. By Lemma \ref{lemma:unions}, we can write $x_S \cdot \vartheta_{i_a} \in J$ as:
    \[
    x_S\cdot\vartheta_{i_a} = x_S\bigg(y_i + \sum_{U\ni i_a} x_U\bigg) \equiv 
    x_S\bigg(y_i + \sum_{U\supseteq T} x_U\bigg) = g_{S,T}.
    \]

\vskip.1in
\noindent
{\sf The case $d>1$.}
Assume $g_{i, S}\in I+J$ and $g_{S, T} \in I+J$ for all $|T| - |S| < d$. 
Again, we choose $i_a\in T\setminus S$. To simplify some notation, let $Y := (\uT\setminus \uS)\setminus \{i\}$. 
Consider the following product in $J$:
\begin{equation*}
    x_S \cdot \vartheta_{i_a} \left[ \left(\sum_{U\supseteq T} x_U \right)^{d-1} +  \prod_{j\in Y}  y_j \right].
\end{equation*}

\noindent We partition the terms of $\vartheta_{i_a}$ according to whether their indexing sets contain $T$ to obtain
\begin{equation}\label{eq:partitionedsum}
    x_S \left[y_i + \sum_{\substack{V\supseteq T}} x_V \right] \left[ \left(\sum_{U\supseteq T} x_U \right)^{d-1} + \prod_{j\in Y}  y_j \right]
    + 
    x_S \sum_{\substack{V\ni i_a \\ V\not\supseteq T}} x_V  \left[ \left(\sum_{U\supseteq T} x_U \right)^{d-1} + \prod_{j\in Y}  y_j  \right].
\end{equation}
Modulo the relations generated by $g_{i, S}$,
the first term in Equation \eqref{eq:partitionedsum} reduces to 
\[x_{S} \left( \sum_{\substack{ T \subseteq U}} x_{U} \right)^{d}  + x_{S}\prod_{j\in (\uT\setminus\uS) }  y_j = g_{S, T}.\]

We now show that every summand in the second term of \eqref{eq:partitionedsum} vanishes. 
By Lemma \ref{lemma:unions}, only $V\supseteq S$ need be considered. 
Fix a $\pi$-colored set $V$ such that $S\cup\{i_a\}\subseteq V$ and $T\not\subseteq V$. 
The contribution of each $x_V$ in the second term in Equation \eqref{eq:partitionedsum} is:
\begin{equation}\label{eq:v-contribution}
    x_Sx_V\left(\sum_{U\supseteq T} x_U \right)^{d-1} + x_Sx_V\prod_{j\in Y} y_j.
\end{equation}
If $T\cup V$ is not $\pi$-colored, then 
$x_V\sum_{U\supseteq T} x_U \equiv 0$ and thus, the first term in \eqref{eq:v-contribution} vanishes.
The union not being $\pi$-colored means that $T$ and $V$ contain different elements of some common color class $E_j$. It follows that $j\in Y$ and the second term in \eqref{eq:v-contribution} is a multiple of $g_{j, V}$.

Suppose instead that $T\cup V$ is some $\pi$-colored set.
We partition the indices $Y$ according to whether they lie in $\uV$ via
\[Y= \underbrace{\uT \setminus \uV}_{:=Y_1} \; \sqcup  \;\underbrace{(\uT\cap \uV)\setminus (\uS\cup \{i\})}_{:=Y_2}.\]
Recall that $|Y| = |Y_1| +|Y_2| = d-1$. Since $T\cup V$ is $\pi$-colored,  Remark \ref{remark:boolean} tells us that
\[|T\cup V| - |V|= |T|+|V|-|T\cap V| -|V| \leq |T|-|S|-1 = d-1.\]
Thus, our inductive hypothesis applies to $g_{V, T\cup V}$  and we can  write  
\[x_V\left(\sum_{U\supseteq T\cup V} x_U \right)^{|Y_1|}  \equiv -x_V\prod_{j\in Y_1} y_j.\]
All of this allows us to rewrite the contribution of $x_V$ shown in \eqref{eq:v-contribution} as:
\begin{equation}\label{eq:v-contribution-rewrite}
   x_Sx_V \left[\left(\sum_{U\supseteq T\cup V} x_U\right)^{d-1} + \prod_{j\in Y_1}y_j\prod_{j\in Y_2} y_j \right] \equiv 
   x_Sx_V\prod_{j\in Y_1}y_j \left[\prod_{j\in Y_2} y_j - \left(\sum_{U\supseteq T\cup V} x_U \right)^{|Y_2|} \right].
\end{equation}

If $Y_2$ is empty, the expression in brackets in \eqref{eq:v-contribution-rewrite} is zero. 
Otherwise, the first term in the brackets, the product, vanishes when multiplied by $x_V$ because $Y_2\subseteq \uV$. 
The second term in the brackets vanishes when multiplied by $\prod_{j\in Y_1} y_j$ because $Y_1\subseteq \uT\subseteq \underline{U}$. 
Every summand in \eqref{eq:v-contribution} therefore vanishes, so we can conclude that $g_{S, T} \equiv 0$ and thus $\bG \subseteq I+J$. \qedhere

\end{proof}

It remains to show that $\bG$ is a Gr\"obner basis, using 
 Buchberger's criterion.   Recall that \emph{Buchberger's criterion}
 says that one needs to check every {\it $S$-polynomial} for $g,g' \in \bG$,
\[
S(g,g'):=S_\prec(g,g')
=\frac{L}{\init g} \cdot g -\frac{L}{\init g'}\cdot g'
\quad\text{ with }\quad L:=\mathrm{lcm}(\init g, \init g'),
\]
and show it reduces to zero when applying the polynomial division algorithm 
with respect to $\bG$ and $\prec$. This task is made easier by the  fact that the
$S$-polynomial trivially reduces to zero  for pairs of polynomials whose leading terms are relatively prime  \cite[Lemma 3.3.1] {AdamsLoustaunau}. 

We will use the following reduction throughout the proof. For brevity, retain the notation  $d := |T\setminus S|$ and introduce ${\textstyle\sum_T} := \sum_{U\supseteq T} x_U$, and $y_{T\setminus S} :=\prod_{i\in \uT\setminus\uS} y_i$.
Thus, for $S\subsetneq T$, the corresponding generator will be written as \[g_{S, T} = x_S\left({\textstyle\sum_T}^d+ y_{T\setminus S}\right).\]

\begin{lemma}\label{lemma:buch-reduction}
Let $S \subsetneq T$ in $\cS$ and put $d := |T\setminus S|$. Modulo $\langle\bG\rangle$:
\begin{enumerate}
    \item  if $V \supsetneq S$ and $T \not\subseteq V$, then $x_V\left({\textstyle\sum_T}^d+y_{T\setminus S}\right) \equiv 0$,
    by multiples with leading monomial $\preceq x_Vx_T^{d}$. Additionally, if $V$ and $T$ are incomparable, then $x_V\left({\textstyle\sum_T}^d-x_T^d+y_{T\setminus S}\right)\equiv 0$
    by multiples with leading monomials $\prec x_Vx_T^d$;
    \item for every $a \geq  1$, we have $\left({\textstyle\sum_S}-x_S\right)^{a}\left({\textstyle\sum_T}^d+y_{T\setminus S}\right) \equiv {\textstyle\sum_T}^{d+a},$ by multiples with leading monomial $\preceq x_{V_0}^{a}x_T^{d}$, where $x_{V_0} := \init({\textstyle\sum_S}-x_S)$.
\end{enumerate}

\end{lemma}

\begin{proof}
We begin by proving {\it(1)}. By Lemma \ref{lemma:unions}, we have $x_V{\textstyle\sum_T} \equiv x_V{\textstyle\sum_{T\cup V}}$, which is $0$ when $T\cup V$ is not a $\pi$-colored set; applying this $d$ times, $x_V{\textstyle\sum_T}^d \equiv x_V{\textstyle\sum_{T\cup V}}^d$.

If $T \cup V$ is not $\pi$-colored, the first term vanishes. For their union to not be $\pi$-colored is for there to be $i\in \uT\cap \uV$ such that $T$ and $V$ contain different elements of $E_i$.  Such an $i$ lies in $\underline T\setminus\underline S$, since otherwise $S$ would agree with both $T$ and $V$ on $E_i$; hence $x_Vy_{T\setminus S}$ is a multiple of $g_{i,V}$.

If $T\cup V$ is $\pi$-colored, set $e := |T\cup V|-|V| = |T|-|T\cap V| \le d$, using $S \subseteq T\cap V$. When $e = d$ we have $T \cap V = S$, so $y_{T\setminus S} = y_{(T\cup V)\setminus V}$ and $x_V({\textstyle\sum_{T\cup V}}^d+y_{T\setminus S}) = g_{V,T\cup V}$. 
When $e < d$, choose $i \in (\underline T\cap\underline V)\setminus\underline S$: then $x_Vy_{T\setminus S}$ is a multiple of $g_{i,V}$, while $g_{V,T\cup V} \equiv 0$ gives $x_V{\textstyle\sum_{T\cup V}}^e \equiv -x_Vy_{T\setminus V}$ and hence
\[x_V{\textstyle\sum_{T\cup V}}^d \equiv -x_Vy_{T\setminus V}{\textstyle\sum_{T\cup V}}^{d-e}.\]
Here, each term carries a factor $x_U$ with $U \supseteq T\cup V$ and a factor $y_i$ with $i \in \underline T\setminus\underline V \subseteq \underline U$. 
In each case, the leading monomial of the generator multiple is at most $x_Vx_T^d$. 
Note that if $V$ and $T$ are incomparable, the term $x_Vx_T^d$ is discarded separately as a multiple of the monomial generator $x_Vx_T$. 
All remaining reductions use generator multiples with strictly smaller leading monomials.

To prove {\it (2)}, we first establish the claim for $a=1$, and then use the resulting identity to increase the exponent one step at a time.
By {\it (1)}, in 
$\sum_{V\supsetneq S}x_V(\sum_T^d+y_{T\setminus S})$, only the terms with $V\supseteq T$ survive.
For those, choosing $i \in \underline T\setminus\underline S$ makes $x_Vy_{T\setminus S}$ a multiple of $g_{i,V}$; hence
\[\left({\textstyle\sum_{S}}-x_S\right)\left({\textstyle\sum_{T}^d}+y_{T\setminus S}\right) \equiv  {\textstyle\sum_{T}}^{d+1}.\]

Multiplying this by ${\textstyle\sum_{T}}^{m-d}$ for any $m > d$ and discarding the terms of $({\textstyle\sum_{S}}-x_S)\,y_{T\setminus S}\,{\textstyle\sum_{T}}^{m-d}$, each of which carries some $x_U$ with $U \supseteq T$ alongside $y_j$ with $j \in \underline T\setminus\underline S \subseteq \underline U$, gives

\[\left({\textstyle\sum_{S}}-x_S\right){\textstyle\sum_{T}}^{m}\equiv  {\textstyle\sum_{T}}^{m+1} \qquad (m > d).\]

Applying the first identity once and the second $a-1$ times yields {\it (2)}. 
At the $j$-th application, the generator multiples are bounded by $x_{V_0}^{a-j+1}x_T^{d+j-1}$. Since $x_T\preceq x_{V_0}$, all these bounds are at most $x_{V_0}^ax_T^d$, as required.
\qedhere

\end{proof}

\begin{proposition}[Proposition \ref{prop:buch}]
    The generating system $\bG$ is a Gr\"obner basis.
\end{proposition}

\begin{proof} 
Throughout, we use $A,B,C,D \in \cS$, and write $x_\emptyset := 1$. As before, let $\equiv$ denote equivalence modulo $I+J$, and we use 
${\textstyle\sum_T} := \sum_{U\supseteq T} x_U$, and $y_{T\setminus S} :=\prod_{i\in \uT\setminus\uS} y_i$.

We say that a representation 
$f = \sum_g h_g g$ is \emph{bounded by $L$} if every nonzero summand $h_g g$ has leading monomial strictly smaller than $L$. 
By Buchberger's criterion, it suffices to show that every $S$-polynomial admits such a representation, with $L$ the least common multiple of the corresponding leading monomials.

If a monomial   is divisible by $y_i^2$ or by $x_Ay_i$ with $i \in \underline A$, it must be in $\langle\bG\rangle$. Also observe that $\init{\textstyle\sum_T} = x_T$, and thus $\init\left({\textstyle\sum_T}^{k}-x_T^{k}\right) \preceq x_T^{k}$.

We refer to $g_{i,\emptyset}$, $g_{i,S}$ with $i\in\uS$, and $g_{A,B}$ with $A,B$ incomparable as the \emph{monomial generators}, and to $g_{A,B}$ with $A\subsetneq B$ as the \emph{non-monomial generators}.
The $S$-polynomial of two monomial generators is $0$. 
For the remaining pairs the product criterion leaves only those whose leading monomials share a factor; since
$\init(g_{A,B}) = x_Ax_B^{|B\setminus A|} $ when $A\subsetneq B$, 
the leading monomial of every non-monomial generator is relatively prime to $y_i^2$.
For two non-monomial generators it leaves exactly three configurations, up to interchanging them: equal top sets, consecutive sets, and equal bottom sets, treated in Cases 2, 3 and 4.

\medskip
\noindent{\sf Case 1: one monomial generator.}
Let $A \subsetneq B$, $d := |B\setminus A|$, and let $m$ be a monomial generator whose leading monomial is not coprime to $x_Ax_B^{d}$. Since $\init m = m$, writing $L := \mathrm{lcm}\left(x_Ax_B^{d}, m\right)$ we have

\[S(g_{A,B},m) = \frac{L}{x_Ax_B^{d}}g_{A,B} - L = 
\frac{L}{x_Ax_B^{d}}\left(g_{A,B}-x_Ax_B^{d}\right) = 
\frac{L}{x_B^{d}}\left[{\textstyle \sum_B}^{d}-x_B^{d}+y_{B\setminus A}\right],\]
so no $S$-polynomial need be computed; only the monomial $\frac{L}{x_B^{d}}$ changes with $m$. 
\begin{itemize}
    \item If $m = g_{i,A}$, then $\frac{L}{x_B^{d}} = x_Ay_i$. The expression is a multiple of $g_{i,A}$. This is also the case if $m=g_{i,B}$ and $i\in \underline{A}$. 
    \item If $m = g_{i,B}$ with $i \in \underline B\setminus\underline A$, then every term of $x_Ay_i\left({\textstyle \sum_B}^{d}-x_B^{d}\right)$ carries a factor $x_U$ with $U \supseteq B$, and $i \in \underline B \subseteq \underline U$; the remaining term $x_A y_i y_{B\setminus A}$ is divisible by $y_i^2$.
    \item If $m = g_{C,D} = x_Cx_D$ with $C,D$ incomparable, we assume $C \in \{A,B\}$, so that $\frac{L}{x_B^{d}} = x_Ax_D$ in either case. 
    If $C = A$, or if $C = B$ and $A,D$ are incomparable, the expression is a multiple of $x_Ax_D$. Otherwise $C = B$ and $A \subsetneq D$.
    Since $B, D$ are incomparable, Lemma \ref{lemma:buch-reduction}(1) gives
$x_D\left({\textstyle\sum_B}^d-x_B^d+y_{B\setminus A}\right)\equiv 0$
by generator multiples with leading monomials strictly smaller than $x_Dx_B^d$.
Multiplying by $x_A$ bounds them by $L$. 
\end{itemize}

\medskip

\noindent {\sf Case 2: equal top sets.} 
Consider $g_{A,C}$ and $g_{B,C}$ with $A \ne B$. If $A,B$ are incomparable, both terms of the $S$-polynomial are divisible by $x_Ax_B = g_{A,B}$, which is strictly smaller than $L$. 

Otherwise assume $A \subsetneq B \subsetneq C$ and put
$a := |B\setminus A|$ and $b := |C\setminus B|$,
so that $L = x_Ax_Bx_C^{a+b}$ and 
$S = x_B g_{A,C}-x_Ax_C^{a}g_{B,C}$. 
Expanding, and then adding and subtracting 
$x_Ax_B{\textstyle \sum_C}^a y_{C\setminus B}$, the $S$-polynomial becomes
\[ x_A\left({\textstyle \sum_C}^a-x_C^{a}\right)g_{B,C} + x_Ax_B\left[y_{C\setminus A} - {\textstyle \sum_C}^a \;y_{C\setminus B}\right].\]
The first summand is a multiple of $g_{B,C}$, with leading monomial $\prec x_Ax_C^{a}x_Bx_C^{b} = L$. In the second, $x_B y_{C\setminus A}$ is divisible by $g_{j,B}$ for any $j \in \underline B\setminus\underline A$, and every term of ${\textstyle \sum_C}^a\,y_{C\setminus B}$ is divisible by $g_{j,U}$ for $j \in \underline C\setminus\underline B$ and the accompanying $U \supseteq C$; both index sets are nonempty, and both leading monomials are $\prec L$.

\medskip

\noindent {\sf Case 3: consecutive sets.}
Consider $A \subsetneq B \subsetneq C$ and set $a := |B\setminus A|$ and $b := |C\setminus B|$. 
The least common multiple of $g_{A, B}$ and $g_{B, C}$ is 
$L = x_Ax_B^{a}x_C^{b}$ and their $S$-polynomial is $x_C^{b}g_{A,B}-x_Ax_B^{a-1}g_{B,C}$.

Adding and subtracting $\left( {\textstyle \sum_C}^b+y_{C\setminus B}\right)g_{A,B}$ and collecting terms gives
\[
-\left( {\textstyle \sum_C}^b -x_C^b+y_{C\setminus B}\right)g_{A,B} 
+ x_A \left({\textstyle \sum_C}^b+y_{C\setminus B}\right)
\left( {\textstyle \sum_B}^a -x_B^a +y_{B\setminus A} \right).
\]
The first summand is a multiple of $g_{A,B}$ and its leading monomial is smaller than $L$. Hence, we can focus on the other terms.

By the binomial theorem, the difference ${\textstyle{\sum_B}}^a-x_B^a$ equals $({\textstyle{\sum_B}}-x_B)^a$ plus terms divisible by $x_B$, each containing a positive power of $\sum_B-x_B$. Since $\init({\textstyle{\sum_B}}-x_B)\prec x_B$, these additional terms, after multiplication by 
$x_A({\textstyle{\sum_C}}^b+y_{C\setminus B})$, are multiples of $g_{B,C}$ with leading monomials strictly smaller than $L$.
Modulo $\langle\bG\rangle$, what remains is
\[ x_A
\left(\left({\textstyle \sum_B}-x_B\right)^a+y_{B\setminus A}\right)
\left({\textstyle \sum_C}^b+y_{C\setminus B}\right).\]
Expanding the product and using the fact that $\underline B\setminus\underline A$ and $\underline C\setminus\underline B$ are disjoint with union $\underline C\setminus\underline A$, so that $y_{B\setminus A}\,y_{C\setminus B} = y_{C\setminus A}$, we can rewrite this term as
\[ x_A\left[\left({\textstyle \sum_B}-x_B\right)^a 
\left({\textstyle \sum_C}^{b}+y_{C\setminus B}\right) + y_{B\setminus A}\,{\textstyle \sum_C}^{b} + y_{C\setminus A}\right].\]
By Lemma \ref{lemma:buch-reduction}(2), the first term inside the brackets is equivalent modulo $\langle\bG\rangle$ to ${\textstyle \sum_C}^{a+b}$.  
Writing $x_{V_0}:=\init(\textstyle{\sum_B}-x_B)\prec x_B$, the corresponding generator multiples, after multiplication by $x_A$, have leading monomials bounded by 
\[
x_Ax_{V_0}^ax_C^b
\prec x_Ax_B^ax_C^b=L.
\]
The second term vanishes modulo the monomial generators, since every monomial in $y_{B\setminus A}{\textstyle\sum_C}^b$ contains a factor $x_Uy_i$, where $U\supseteq C$ and $i\in\underline B\setminus\underline A$.
All that remains is 
\[x_A\left({\textstyle \sum_C}^{a+b} +y_{C\setminus A}\right) = g_{A,C}. \]
\noindent Since $\init(g_{A,C})=x_Ax_C^{a+b}\prec x_Ax_B^ax_C^b=L$,
the $S$-polynomial admits a representation bounded by $L$, as required.

\medskip

\noindent {\sf Case 4: equal bottom sets.}
Consider $g_{A,B}$ and $g_{A,C}$ where  $A \subsetneq B$ and $A \subsetneq C$, with $B,C$ distinct. If $A = \emptyset$, the leading monomials $x_B^{|B|}$ and $x_C^{|C|}$ are coprime. Otherwise $L = x_Ax_B^{|B\setminus A|}x_C^{|C\setminus A|}$.

Whether $B$ and $C$ are comparable or not, the leading monomial of $g_{B,C}$ divides $L$.
If $B$ and $C$ are incomparable, the $S$-polynomials of $g_{B,C} =x_Bx_C$ with $g_{A,B}$ and $g_{A,C}$ have already been handled in Case 1. 
 
Now, suppose $B\subsetneq C$. The $S$-polynomial of $g_{A,B}$ and $g_{B,C}$ is covered by Case 3, while that of $g_{B,C}$ and $g_{A,C}$ is covered by Case 2. 
Thus, in either case, Buchberger's chain criterion shows that $S(g_{A,B},g_{A,C})$ admits a representation bounded by $L$, as required.
 \qedhere

\end{proof}

\printbibliography

@article{stemb94,
    AUTHOR = {Stembridge, John R.},
     TITLE = {Some permutation representations of Weyl groups associated
              with the cohomology of toric varieties},
   JOURNAL = {Adv. Math.},
  FJOURNAL = {Advances in Mathematics},
    VOLUME = {106},
      YEAR = {1994},
    NUMBER = {2},
     PAGES = {244--301},
      ISSN = {0001-8708,1090-2082},
   MRCLASS = {20C15 (13F50 14M25 20F55 20H15)},
  MRNUMBER = {1279220},
MRREVIEWER = {Robert\ B.\ Howlett},
       DOI = {10.1006/aima.1994.1058},
}

@article {stemb92,
    AUTHOR = {Stembridge, John R.},
     TITLE = {Eulerian numbers, tableaux, and the {B}etti numbers of a toric
              variety},
   JOURNAL = {Discrete Math.},
  FJOURNAL = {Discrete Mathematics},
    VOLUME = {99},
      YEAR = {1992},
    NUMBER = {1-3},
     PAGES = {307--320},
      ISSN = {0012-365X,1872-681X},
   MRCLASS = {05E10 (05A15 05E05 14M25 20C30)},
  MRNUMBER = {1158793},
MRREVIEWER = {A.\ Kerber},
       DOI = {10.1016/0012-365X(92)90378-S},
}

@article {athan-sav,
    AUTHOR = {Athanasiadis, Christos A. and Savvidou, Christina},
     TITLE = {The local {$h$}-vector of the cluster subdivision of a
              simplex},
   JOURNAL = {S\'em. Lothar. Combin.},
  FJOURNAL = {S\'eminaire Lotharingien de Combinatoire},
    VOLUME = {66},
      YEAR = {2011/12},
     PAGES = {Art. B66c, 21},
      ISSN = {1286-4889},
   MRCLASS = {05E45 (52B05 55U10)},
  MRNUMBER = {2971012},
}

@article {athan,
    AUTHOR = {Athanasiadis, Christos A.},
     TITLE = {Gamma-positivity in combinatorics and geometry},
   JOURNAL = {S\'em. Lothar. Combin.},
  FJOURNAL = {S\'eminaire Lotharingien de Combinatoire},
    VOLUME = {77},
      YEAR = {[2016--2018]},
     PAGES = {Art. B77i, 64},
      ISSN = {1286-4889},
   MRCLASS = {05E05 (05A05 05A15 05E45 06A11 20B30 20F55)},
  MRNUMBER = {3878174},
MRREVIEWER = {Christian\ Stump},
}

@article {FY,
   AUTHOR = {Feichtner, Eva Maria and Yuzvinsky, Sergey},
     TITLE = {Chow rings of toric varieties defined by atomic lattices},
    JOURNAL = {Inventiones Mathematicae},
    VOLUME = {155},
      YEAR = {2004},
    NUMBER = {3},
     PAGES = {515--536},
      ISSN = {0020-9910,1432-1297},
   MRCLASS = {14C15 (14M25)},
  MRNUMBER = {2038195},
MRREVIEWER = {G.\ K.\ Sankaran},
       DOI = {10.1007/s00222-003-0327-2}, }

@book {AdamsLoustaunau,
    AUTHOR = {Adams, William W. and Loustaunau, Philippe},
     TITLE = {An introduction to {G}r\"obner bases},
    SERIES = {Graduate Studies in Mathematics},
    VOLUME = {3},
 PUBLISHER = {American Mathematical Society, Providence, RI},
      YEAR = {1994},
     PAGES = {xiv+289},
      ISBN = {0-8218-3804-0},
   MRCLASS = {13P10 (13-01 68Q40)},
  MRNUMBER = {1287608},
MRREVIEWER = {Joachim\ Apel},
       DOI = {10.1090/gsm/003},
}

@article{deConcini-Procesi,
  author   = {De Concini, C. and Procesi, C.},
  title    = {{W}onderful models of subspace arrangements},
  fjournal = {Selecta Mathematica. New Series},
  journal  = {Sel. Math., New Ser.},
  issn     = {1022-1824},
  volume   = {1},
  number   = {3},
  pages    = {459--494},
  year     = {1995},
  language = {English},
  doi      = {10.1007/BF01589496},
  zbmath   = {838584},
  zbl      = {0842.14038}
}

@article {multi_main,
    AUTHOR = {Clader, Emily and Damiolini, Chiara and Eur, Christopher and
              Huang, Daoji and Li, Shiyue},
     TITLE = {Multimatroids and rational curves with cyclic action},
   JOURNAL = {Int. Math. Res. Not. IMRN},
  FJOURNAL = {International Mathematics Research Notices. IMRN},
      YEAR = {2024},
    NUMBER = {12},
     PAGES = {9743--9777},
      ISSN = {1073-7928,1687-0247},
   MRCLASS = {05B35 (14T15)},
  MRNUMBER = {4761776},
       DOI = {10.1093/imrn/rnae069},
}

@article {multi1,
    AUTHOR = {Clader, Emily and Damiolini, Chiara and Huang, Daoji and Li,
              Shiyue and Ramadas, Rohini},
     TITLE = {Permutohedral complexes and rational curves with cyclic
              action},
   JOURNAL = {Manuscripta Math.},
  FJOURNAL = {Manuscripta Mathematica},
    VOLUME = {172},
      YEAR = {2023},
    NUMBER = {3-4},
     PAGES = {805--856},
      ISSN = {0025-2611,1432-1785},
   MRCLASS = {14H10 (52B05)},
  MRNUMBER = {4651105},
MRREVIEWER = {Kelly\ Jabbusch},
       DOI = {10.1007/s00229-022-01419-6},
}

@article {multi2,
    AUTHOR = {Clader, Emily and Damiolini, Chiara and Li, Shiyue and
              Ramadas, Rohini},
     TITLE = {Wonderful compactifications and rational curves with cyclic
              action},
   JOURNAL = {Forum Math. Sigma},
  FJOURNAL = {Forum of Mathematics. Sigma},
    VOLUME = {11},
      YEAR = {2023},
     PAGES = {Paper No. e29, 32},
      ISSN = {2050-5094},
   MRCLASS = {14H10 (14M27 14N20)},
  MRNUMBER = {4575359},
MRREVIEWER = {Dragos\ Nicolae\ Oprea},
       DOI = {10.1017/fms.2023.26},
}

@article {liao,
    AUTHOR = {Liao, Hsin-Chieh},
     TITLE = {Chow rings and augmented {C}how rings of uniform matroids and
              their {$q$}-analogs},
   JOURNAL = {Int. Math. Res. Not. IMRN},
  FJOURNAL = {International Mathematics Research Notices. IMRN},
      YEAR = {2025},
    NUMBER = {13},
     PAGES = {Paper No. rnaf198, 34},
      ISSN = {1073-7928,1687-0247},
   MRCLASS = {05B35 (14C15 52B40)},
  MRNUMBER = {4929420},
MRREVIEWER = {Joseph\ Kung},
       DOI = {10.1093/imrn/rnaf198},
}

@article {DL,
    AUTHOR = {Dolgachev, Igor and Lunts, Valery},
     TITLE = {A character formula for the representation of a {W}eyl group
              in the cohomology of the associated toric variety},
   JOURNAL = {J. Algebra},
  FJOURNAL = {Journal of Algebra},
    VOLUME = {168},
      YEAR = {1994},
    NUMBER = {3},
     PAGES = {741--772},
      ISSN = {0021-8693,1090-266X},
   MRCLASS = {20C15 (14F25 20F55)},
  MRNUMBER = {1293622},
MRREVIEWER = {Robert\ B\'edard},
       DOI = {10.1006/jabr.1994.1251},
}

@incollection {procesi,
    AUTHOR = {Procesi, Claudio},
     TITLE = {The toric variety associated to {W}eyl chambers},
 BOOKTITLE = {Mots},
    SERIES = {Lang. Raison. Calc.},
     PAGES = {153--161},
 PUBLISHER = {Herm\`es, Paris},
      YEAR = {1990},
      ISBN = {2-86601-206-2},
   MRCLASS = {14M25 (20C30 20F55)},
  MRNUMBER = {1252661},
MRREVIEWER = {T.\ Oda},
}

@article {bouchet1,
    AUTHOR = {Bouchet, Andr\'e},
     TITLE = {Multimatroids. {I}. {C}overings by independent sets},
   JOURNAL = {SIAM J. Discrete Math.},
  FJOURNAL = {SIAM Journal on Discrete Mathematics},
    VOLUME = {10},
      YEAR = {1997},
    NUMBER = {4},
     PAGES = {626--646},
      ISSN = {0895-4801},
   MRCLASS = {05B35},
  MRNUMBER = {1477659},
MRREVIEWER = {Gary\ Gordon},
       DOI = {10.1137/S0895480193242591},
}

@article {bouchet2,
    AUTHOR = {Bouchet, Andr\'e},
     TITLE = {Multimatroids. {II}. {O}rthogonality, minors and connectivity},
   JOURNAL = {Electron. J. Combin.},
  FJOURNAL = {Electronic Journal of Combinatorics},
    VOLUME = {5},
      YEAR = {1998},
     PAGES = {Research Paper 8, 25},
      ISSN = {1077-8926},
   MRCLASS = {05B35},
  MRNUMBER = {1491784},
MRREVIEWER = {Gary\ Gordon},
       DOI = {10.37236/1346},
}

@incollection {bouchet3,
    AUTHOR = {Bouchet, Andr\'e},
     TITLE = {Multimatroids. {III}. {T}ightness and fundamental graphs},
      NOTE = {Combinatorial geometries (Luminy, 1999)},
   JOURNAL = {European J. Combin.},
  FJOURNAL = {European Journal of Combinatorics},
    VOLUME = {22},
      YEAR = {2001},
    NUMBER = {5},
     PAGES = {657--677},
      ISSN = {0195-6698,1095-9971},
   MRCLASS = {05B35},
  MRNUMBER = {1845490},
MRREVIEWER = {Gary\ Gordon},
       DOI = {10.1006/eujc.2000.0486},
}

@article {bouchet4,
    AUTHOR = {Bouchet, Andr\'e},
     TITLE = {Multimatroids. {IV}. {C}hain-group representations},
   JOURNAL = {Linear Algebra Appl.},
  FJOURNAL = {Linear Algebra and its Applications},
    VOLUME = {277},
      YEAR = {1998},
    NUMBER = {1-3},
     PAGES = {271--289},
      ISSN = {0024-3795,1873-1856},
   MRCLASS = {05B35},
  MRNUMBER = {1624564},
MRREVIEWER = {Gary\ Gordon},
       DOI = {10.1016/S0024-3795(97)10041-6},
}

@article {bouchet-delta,
    AUTHOR = {Bouchet, Andr\'e},
     TITLE = {Greedy algorithm and symmetric matroids},
   JOURNAL = {Math. Programming},
  FJOURNAL = {Mathematical Programming},
    VOLUME = {38},
      YEAR = {1987},
    NUMBER = {2},
     PAGES = {147--159},
      ISSN = {0025-5610,1436-4646},
   MRCLASS = {05B35 (90C27)},
  MRNUMBER = {904585},
MRREVIEWER = {Ulrich\ Faigle},
       DOI = {10.1007/BF02604639},
}

@article{stanley-weyl,
   AUTHOR = {Stanley, Richard P.},
     TITLE = {Weyl groups, the hard {L}efschetz theorem, and the {S}perner property},
   JOURNAL = {SIAM J. Algebraic Discrete Methods},
  FJOURNAL = {Society for Industrial and Applied Mathematics. Journal on Algebraic and Discrete Methods},
    VOLUME = {1},
      YEAR = {1980},
    NUMBER = {2},
     PAGES = {168--184},
      ISSN = {0196-5212},
       DOI = {10.1137/0601021},
}

@article {ADH,
    AUTHOR = {Ardila, Federico and Denham, Graham and Huh, June},
     TITLE = {Lagrangian geometry of matroids},
    JOURNAL = {Journal of the American Mathematical Society},
    VOLUME = {36},
      YEAR = {2023},
    NUMBER = {3},
     PAGES = {727--794},
      ISSN = {0894-0347,1088-6834},
   MRCLASS = {05B35 (14T15 14T20)},
  MRNUMBER = {4583774},
       DOI = {10.1090/jams/1009}, }

@article{brenti,
     AUTHOR = {Brenti, Francesco},
     TITLE = {Unimodal polynomials arising from symmetric functions},
   JOURNAL = {Proc. Amer. Math. Soc.},
  FJOURNAL = {Proceedings of the American Mathematical Society},
    VOLUME = {108},
      YEAR = {1990},
    NUMBER = {4},
     PAGES = {1133--1141},
      ISSN = {0002-9939,1088-6826},
       DOI = {10.2307/2047981},
}

@article {ANR,
    AUTHOR = {Angarone, Robert and Nathanson, Anastasia and Reiner, Victor},
     TITLE = {Chow rings of matroids as permutation representations},
   JOURNAL = {J. Lond. Math. Soc. (2)},
  FJOURNAL = {Journal of the London Mathematical Society. Second Series},
    VOLUME = {111},
      YEAR = {2025},
    NUMBER = {1},
     PAGES = {Paper No. e70039, 36},
      ISSN = {0024-6107,1469-7750},
   MRCLASS = {05B35},
  MRNUMBER = {4839888},
       DOI = {10.1112/jlms.70039},
}
\end{document}